\documentclass[10pt,a4paper]{article}
\usepackage[a4paper,top=0.75in,bottom=0.75in,left=0.80in,right=0.80in]{geometry}

\usepackage{amsmath,amssymb,amsfonts,mathtools}
\usepackage{booktabs,multirow}
\usepackage{graphicx}
\usepackage{subcaption}
\usepackage{placeins}
\usepackage{algorithm}
\usepackage{algorithmic}
\usepackage{xcolor}
\usepackage{hyperref}
\hypersetup{colorlinks=true,linkcolor=blue,citecolor=red,urlcolor=magenta}

\newcommand{\bx}{\boldsymbol{x}}
\newcommand{\bw}{\boldsymbol{w}}
\newcommand{\bc}{\boldsymbol{c}}
\newcommand{\balpha}{\boldsymbol{\alpha}}
\newcommand{\br}{\boldsymbol{r}}
\newcommand{\bs}{\boldsymbol{s}}
\newcommand{\bxi}{\boldsymbol{\xi}}
\newcommand{\ba}{\boldsymbol{a}}
\newcommand{\bb}{\boldsymbol{b}}

\newcommand{\bk}{\boldsymbol{k}}
\newcommand{\bh}{\boldsymbol{h}}
\newcommand{\bt}{\boldsymbol{t}}
\newcommand{\by}{\boldsymbol{y}}
\newcommand{\R}{\mathbb{R}}

\numberwithin{table}{section}
\numberwithin{figure}{section}
\begin{document}

\title{Spectrally Localized Randomized Neural Trial Spaces for Multiscale PDEs}
\author{Jingbo Sun \qquad Shuxing Cao \qquad Fei Wang\\[2mm]
\small School of Mathematics and Statistics, Xi'an Jiaotong University,\\
\small Xi'an 710049, Shaanxi, China\\
\small \texttt{jingbosun@xjtu.edu.cn};
\texttt{csx.417@stu.xjtu.edu.cn};\\
\small \texttt{feiwang.xjtu@xjtu.edu.cn}\\
\small Corresponding author: Fei Wang}
\date{}

\maketitle

\begin{abstract}
Randomized neural networks fix the hidden parameters and determine only the
output coefficients by linear least squares, but generic feature distributions
may miss frequency regions required by multiscale PDEs. We introduce
spectrally localized randomized neural trial spaces constructed directly from
known PDE coefficients and source terms. Smooth feature groups represent
coarse-scale components, while oscillatory groups target operator-informed
spectral regions. When nonzero source modes are available, coupled spectral
families are ranked and retained according to cumulative spectral-score
coverage. When no significant nonzero source mode remains, the
lowest significant directional coefficient carriers provide a conservative
fallback without using solution data. The resulting discretizations are the Spectral Localization Multiscale
Randomized Neural Network Collocation Method (SL-MsRaNN-CM) and Galerkin
Method (SL-MsRaNN-GM), which use collocation and local Galerkin enforcement,
respectively. Optional reduced adaptation adjusts only group-level
distribution parameters while preserving a linear solve for the output layer.
Numerical experiments in one, two, three, and eight dimensions, including
non-manufactured, perforated-domain, and tensorized problems, demonstrate the
benefits of problem-informed spectral placement, additional localized spectral
groups, and increased within-group feature density.
\end{abstract}

\noindent\textbf{Keywords:} multiscale PDE; randomized neural networks;
spectral localization; collocation method; Galerkin method

\medskip
\noindent\textbf{Mathematics Subject Classification (2020):}
68T07; 65N35; 65N30

\section{Introduction}
\label{sec:introduction}

Multiscale partial differential equations (PDEs) arise in composite materials (\cite{mh}), porous media (\cite{bj}), and turbulent transport (\cite{ma}). Their solutions can combine smooth components with oscillations separated by several orders of magnitude, while variable coefficients transfer energy between spectral bands. Uniformly resolving every fine scale is expensive. This has motivated multiscale finite element methods (\cite{hou,hou2,EY,EY2}), heterogeneous multiscale methods (\cite{E,E2}), generalized multiscale finite element methods (\cite{Ba,EY3,AE,Fu}), and localized orthogonal decomposition (\cite{Yu,HP}). These methods provide principled reduced descriptions of fine-scale behavior, but their local solves and geometric discretizations can become demanding when the domain is perforated or the spatial dimension is high.

Neural PDE solvers offer flexible mesh-free or weak-form trial spaces. Representative approaches include physics-informed neural networks (\cite{PINN}), the deep Galerkin method (\cite{DGM}), weak adversarial networks (\cite{WAN}), DeepONet (\cite{Ll,Lath}), and Fourier neural operators (\cite{lzy,lkj}). Multiscale solutions nevertheless expose a specific difficulty: standard networks tend to resolve low frequencies before high frequencies (\cite{Xu1,Luo,Luo2}). Radial scaling, parallel subnetworks, periodic activations, and homogenization-informed constructions improve high-frequency representation (\cite{Wang,Li,lixian,lwt,lhjl,wj}), but usually retain a large nonlinear training problem.

Randomized neural networks provide a different computational model. Hidden parameters are sampled and fixed, leaving only linear output coefficients to be determined. Local extreme learning machines, randomized neural networks, transferable neural networks, random feature methods, and related randomized discretizations have shown that this separation can produce effective PDE solvers (\cite{dongsc,wyr,sy,sun,sunjb1,haoning,liyl,ZhangBaoJuZhang2024,chenRFM}). For multiscale PDEs, however, a generic sampling distribution may provide insufficient coverage of frequency ranges relevant to the solution. Simply increasing the width may therefore be inefficient if the sampling distribution remains poorly aligned with the relevant spectral regions. This motivates a central question: how can known PDE coefficients and
source terms be used to construct a randomized feature distribution
that is aligned with the spectral structure required by the PDE solution?

Chen et al. observed that spectral information in a known
forcing term can guide the sampling distribution of random features (\cite{chenRFM}). The
present work builds on this general observation but addresses a different
construction problem: coefficient and source spectra are combined through the
frequency-coupling structure of the differential operator, the resulting
sum--difference targets are organized into localized spectral families, and
the number of retained families is selected by a common coverage rule. Thus,
the contribution is not spectral guidance from the forcing term alone, but an
operator-informed construction of the complete randomized trial-space
distribution.

We address this problem by constructing \emph{spectrally localized randomized
neural trial spaces}. Rather than increasing the width of a generic random
feature bank, we use spectral information from known coefficient and source
terms to design the feature distribution itself. Smooth randomized $\tanh$
groups represent the coarse component, while oscillatory sine groups represent
operator-informed spectral families. When the source supplies
solution-side spectral candidates, the detected families are ranked by their
captured spectral-score mass, and $K$ is determined by the three-case coverage
rule in Eq.~\eqref{eq:tau_k}, including its zero-family and
unattainable-coverage cases. When the source has no nonzero oscillatory
content, a coefficient-carrier fallback uses the lowest significant directional coefficient modes
as conservative localization centers. Fourier or
cosine/sine transforms are used according to the problem structure. This common
trial-space construction is then paired with either collocation or a local
Galerkin discretization. Its distribution can be used directly or, when
beneficial, adapted through a small number of group centers and widths; in all
cases, the output coefficients are determined by linear least squares.

We refer to the two realizations as the Spectral Localization Multiscale
Randomized Neural Network Collocation Method (SL-MsRaNN-CM) and the Spectral
Localization Multiscale Randomized Neural Network Galerkin Method
(SL-MsRaNN-GM), respectively.

The main contributions are:
\begin{enumerate}
\item an operator-informed mechanism that constructs localized randomized
trial-space distributions from known coefficient and source terms, using
Fourier coupling to organize candidate modes into spectral families;
\item a coverage-based rule that determines the number $K$ of retained
high-frequency families from their cumulative spectral-score coverage, together
with a coefficient-carrier fallback for the special case in which the source
provides no nonzero solution-side spectral seed, followed when needed by reduced
distribution-parameter adaptation of group centers and widths;
\item collocation and local Galerkin realizations of the same trial-space design, together with numerical evidence in dimensions one through eight that examines the effects of spectral placement, spectral coverage, feature count, and spatial localization.
\end{enumerate}

Capacity experiments first assess the approximation ability of the trial space when the relevant spectral regions are supplied. PDE-informed experiments then construct the spectral regions and determine $K$, or prescribe it for a controlled enrichment study, using only the known coefficient and source terms. For comparison, we use a broad problem-independent feature distribution, denoted Generic. Generic comparisons, where included, use the same $K$, grouped architecture, feature budget, and PDE discretization as the corresponding PDE-informed configuration, but replace the PDE-informed spectral centers, orientations when applicable, and bandwidths by a broad generic distribution. These comparisons help isolate the effect of spectral placement from that of feature count.

The remainder of the paper is organized as follows. Section~\ref{sec:problem} introduces the model problem and randomized trial space. Section~\ref{sec:method} presents spectral localization and the two discretizations. Section~\ref{sec:experiments} reports the numerical evidence, and Section~\ref{sec:conclusion} concludes the paper.

\section{Problem setting and structured randomized trial space}
\label{sec:problem}

We consider the variable-coefficient elliptic problem
\begin{equation}
\label{eq:model}
\begin{aligned}
 -\nabla\!\cdot\!\bigl(A(\bx)\nabla u(\bx)\bigr)+q(\bx)u(\bx)&=f(\bx), &&\bx\in\Omega\subset\R^d,\\
 u(\bx)&=g(\bx), &&\bx\in\partial\Omega,
\end{aligned}
\end{equation}
Here $A\in L^\infty(\Omega;\mathbb R^{d\times d})$ is symmetric and
uniformly elliptic, $q\in L^\infty(\Omega)$ with $q\geq0$, and the data
have the regularity needed by the selected discretization. In particular,
the strong collocation formulation assumes $A\in W^{1,\infty}$ or the
corresponding piecewise regularity away from interfaces. The local Galerkin
formulation additionally requires the normal fluxes on subdomain boundaries
to be well defined; a sufficient assumption for the present construction is
$A|_{\Omega_s}\in W^{1,\infty}(\Omega_s)$ on every subdomain, while $q$
enters only through volume integrals.

The spectral-localization implementation and numerical experiments
in this work consider $q=0$ or a non-oscillatory constant $q$. Accordingly,
the spectral detector uses the known coefficient $A$ and source term $f$; a
constant reaction term introduces no additional spectral shifts.

For fixed group-level distribution parameters $\rho$, the approximation is linear in the output coefficients $\balpha$:
\begin{equation}
\label{eq:trial}
 u_{\rho,\balpha}(\bx)=\sum_{j=1}^{M}\alpha_j\phi_j(\bx;\rho),
\end{equation}
Once the output coefficients have been determined by the corresponding least-squares problem, we suppress their dependence in the notation and write the resulting approximation simply as $u_\rho$. We use a $2{:}1{:}K$ group structure consisting of two smooth tanh groups, one low-frequency sine group, and $K$ additional high-frequency sine groups, where $K\in \mathbb{N}_0$. Thus, $K=0$ is permitted when no unexplained high-frequency family is retained by the spectral detector. A sine feature in group $\ell$ is sampled as
\begin{equation}
\label{eq:sinebank}
 \phi_{\ell,j}(\bx)
 =
 \sin(\bw_{\ell,j}\!\cdot\!\bx+b_{\ell,j}),
 \qquad
 \bw_{\ell,j}
 =
 \bs_{\ell,j}\odot\bc_\ell
 +
 \br_\ell\odot\bxi_{\ell,j},
\end{equation}
with
$\bs_{\ell,j}\in\{-1,1\}^d$,
$\bxi_{\ell,j}\sim\mathcal U(-1,1)^d$, and
$b_{\ell,j}\sim\mathcal U(0,2\pi)$.
Here $\bc_\ell$ specifies the spectral center of the oscillatory
feature group, and $\br_\ell$ controls the componentwise sampling
spread of the feature distribution. The two smooth groups have complementary roles: a coarse $\tanh$ group uses a small weight scale to represent the slowly varying background, while a finer $\tanh$ group uses a larger scale to represent smooth transitions that are not efficiently described by a single oscillatory band. Smooth $\tanh$ features use zero-centered weights with spatial anchors,
\begin{equation}
 \phi_{\ell,j}(\bx)
 =
 \tanh\!\left(
 \bw_{\ell,j}\!\cdot(\bx-\ba_{\ell,j})
 \right),
 \qquad
 \bw_{\ell,j}
 =
 \br_\ell\odot\bxi_{\ell,j},
\end{equation}
where $\ba_{\ell,j}$ is sampled in the corresponding physical domain, or in the associated local subdomain when spatial decomposition is used. The underlying random draws are fixed for each realization, whereas
the group-level distribution parameters may subsequently undergo
reduced distribution-parameter adaptation.
The coefficients
$\balpha=(\alpha_1,\ldots,\alpha_M)^T$
remain linear output parameters.
When each group contains $N_w$ features, the total number of features is
\begin{equation}
 M=(K+3)N_w.
\end{equation}

\begin{figure}[htbp]
\centering
\includegraphics[width=0.8\textwidth]{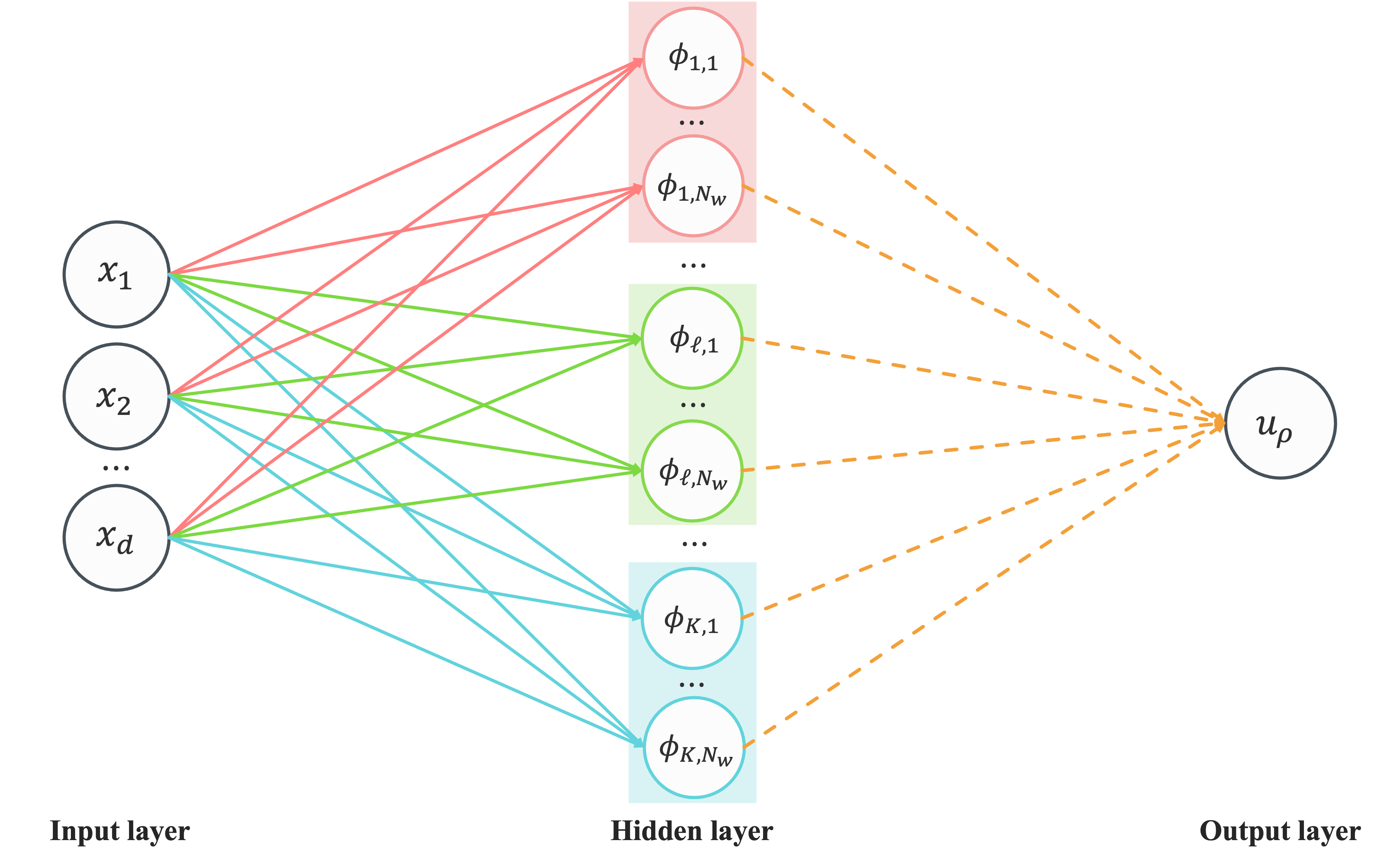}
\caption{Multiscale Randomized Neural Network with grouped feature distributions. The random variables within each group are sampled once, while the output coefficients are determined from the PDE discretization}
\label{fig:msrann_architecture}
\end{figure}

Figure~\ref{fig:msrann_architecture} illustrates the grouped architecture and the separation between the randomized feature construction and the linear output coefficients.

For tensorized high-dimensional problems, we follow the rank-one
tensor neural-network (\cite{wyf}) construction of Wang, Xie, and Jin 
and write each feature as
\begin{equation}
\label{eq:tensorfeature}
 \Phi_{\ell,j}(\bx)
 =
 \prod_{i=1}^{d}\phi_{\ell,j,i}(x_i).
\end{equation}
The one-dimensional factors retain the same grouped distribution principle, while their phase convention may be chosen to match the spectral basis and boundary structure of the problem.
This factorized form retains analytic first and second derivatives
while avoiding a full tensor-product discretization.

\subsection{Distribution parameters and linear coefficients}
\label{sec:parameter_hierarchy}

The construction separates fixed random draws, group-level distribution
parameters, and linear output coefficients. Once a realization is
sampled, the random signs, reference variables, phases, and anchors
remain fixed. We use $\rho$ to denote the group-level parameters that
define the feature distributions, namely the componentwise scales
of all feature groups together with the componentwise centers of the
oscillatory groups. For fixed $\rho$, the
approximation is linear in $\balpha$. If reduced
distribution-parameter adaptation is used, only the small set of
distribution parameters in $\rho$ is adjusted, while the
output coefficients are recomputed from a linear least-squares problem.

The roles of these parameters are distinct: $K$ determines the number of high-frequency groups, their centers
determine spectral locations, their sampling spreads determine the
feature distributions, and the output coefficients represent the
solution within the resulting trial space. The PDE-informed selection of $K$, the spectral centers, and the
bandwidths is described in Section~\ref{sec:pde_spectral_localization}.

\section{Spectrally localized randomized neural discretizations}
\label{sec:method}

The method first constructs a spectral score from the oscillatory
information in the known coefficient and source terms. When source-side
candidates are available, their significant high-frequency regions are grouped
and enough families are retained to meet $\tau_{\rm spec}$; when they are not,
the coefficient-carrier fallback supplies conservative centers. These regions prescribe the centers and baseline
bandwidths of the randomized trial space; the distribution is then used
directly or adapted through independent residual validation, while CM or
GM determines the linear output coefficients. Solution-informed trial
spaces are used only for controlled capacity studies. Matched Generic
comparisons keep the same $K$, feature count, and PDE discretization but
replace PDE-informed placement by a broad problem-independent distribution.

\subsection{PDE-informed spectral localization and high-frequency group selection}
\label{sec:pde_spectral_localization}

For the source-seeded PDE-informed setting, the spectral construction can be
summarized as
\begin{equation}
\label{eq:pipeline}
\mathcal D_{\rm spec}
\longrightarrow
P_{\rm PDE}
\longrightarrow
\{\mathcal B_r\}_{r=1}^{N_{\rm fam}}
\xrightarrow{\;\tau_{\rm spec}\;}
K
\longrightarrow
\rho^{(0)}
\longrightarrow
\mathcal V_{\rho^{(0)}} .
\end{equation}
In the coefficient-carrier branch, the middle stages are replaced by
an ordering of coefficient-spectrum centers and their cumulative coefficient
power, while the construction of $\rho^{(0)}$ and the subsequent CM or GM solve
are unchanged.
Here $\mathcal D_{\rm spec}$ denotes the prescribed spectrally informative subset of the known PDE fields, such as coefficient and source terms. The choice of $\mathcal D_{\rm spec}$ and the corresponding transform is problem dependent and is specified for each class of examples.
$P_{\rm PDE}$ denotes the spectral score constructed from
$\mathcal D_{\rm spec}$, $\mathcal B_r$ are the detected
high-frequency regions, and $\rho^{(0)}$ denotes the corresponding
initial feature-distribution parameters. For a fixed
random realization, $\rho^{(0)}$ determines the randomized trial space
$\mathcal V_{\rho^{(0)}}$; CM or GM subsequently determines the output
coefficients in this space.

The spectral representation is chosen according to the known
coefficient and source terms and to the structure of the problem,
including the boundary conditions and tensor-product structure when
relevant. Regardless of the representation used, $K$ denotes the
number of retained high-frequency groups rather than the number of
individual transform coefficients.

For the one- and two-dimensional manufactured problems, the
oscillatory coefficient components and source term are analyzed
through a joint Fourier-based spectral score. Let $z_\nu$ denote
the coefficient components and source field supplied to the spectral analysis.
With $\varepsilon_{\rm std}=10^{-14}$, define
\begin{equation}
\label{eq:joint_power}
\widetilde z_\nu
=
\frac{
z_\nu-\operatorname{mean}(z_\nu)
}{
\max\{\operatorname{std}(z_\nu),\varepsilon_{\rm std}\}
},
\qquad
P_{\rm joint}(\bk)
=
\sum_\nu
\eta_\nu
\left|
\mathcal F\widetilde z_\nu(\bk)
\right|^2 ,
\end{equation}
where $\bk=(k_1,\ldots,k_d)$ is the angular-frequency vector of a
discrete Fourier mode and $\mathcal F$ is the discrete Fourier transform. A
strictly constant field has zero centered numerator and therefore contributes
no nonzero-frequency power, while the denominator floor makes the definition
finite. If all supplied fields are constant, $P_{\rm joint}\equiv0$ and no
oscillatory spectral candidate is introduced.
$P_{\rm joint}(\bk)$ is the weighted spectral power at angular
frequency $\bk$, and the fixed weights $\eta_\nu\geq0$ balance the
contributions of the coefficient and source terms. Thus,
$P_{\rm joint}$ provides the spectral score $P_{\rm PDE}$ for these
examples.

The one-dimensional joint score uses
$(\eta_A,\eta_f)=(0.5,1)$, and the two-dimensional score uses
$(\eta_{A_{11}},\eta_{A_{22}},\eta_f)=(0.25,0.25,1)$.
For the reported one- and two-dimensional joint-FFT detectors,
an index $\boldsymbol n$ on a domain with side lengths $L_i$ is converted to
$k_i=2\pi n_i/L_i$. Componentwise sign-related modes are folded by replacing
$\bk$ with $|\bk|$ and summing their scores; the zero mode is removed and an
even-grid Nyquist mode is counted once. A folded joint-spectrum bin is
significant when its score is at least $10^{-10}$ of the largest retained
score. Among the at most 100 highest-scoring significant nonzero bins (nonaxis
bins in two dimensions), the bin of smallest frequency norm is the low-band
representative. The high-frequency pool begins four transform bins beyond
this representative along the oscillatory coordinate.

\noindent\textbf{Proposition (operator-induced Fourier coupling).}
Let $\mathcal L u=-\nabla\cdot(A\nabla u)+qu$ on the periodic torus
$\mathbb T^d$. Suppose that $A$, $q$, and $u$ are trigonometric polynomials,
or are sufficiently regular for the following Fourier products and
derivatives to be evaluated termwise. Write
\begin{equation}
\label{eq:fourier_expansions}
A(\bx)=\sum_{\ba}\widehat A_{\ba}e^{\mathrm i\ba\cdot\bx},
\qquad
q(\bx)=\sum_{\ba}\widehat q_{\ba}e^{\mathrm i\ba\cdot\bx},
\qquad
u(\bx)=\sum_{\bk}\widehat u_{\bk}e^{\mathrm i\bk\cdot\bx}.
\end{equation}
Then the Fourier coefficient of $\mathcal Lu$ at mode $\boldsymbol n$ is
\begin{equation}
\label{eq:fourier_coupling}
\widehat{\mathcal Lu}_{\boldsymbol n}
=
\sum_{\ba+\bk=\boldsymbol n}
\left(
\boldsymbol n^{T}\widehat A_{\ba}\bk+\widehat q_{\ba}
\right)\widehat u_{\bk}.
\end{equation}
Consequently,
\begin{equation}
\label{eq:fourier_support}
\operatorname{supp}\widehat{\mathcal Lu}
\subseteq
\bigl(\operatorname{supp}\widehat A\oplus
\operatorname{supp}\widehat u\bigr)
\cup
\bigl(\operatorname{supp}\widehat q\oplus
\operatorname{supp}\widehat u\bigr),
\end{equation}
where $\oplus$ is the Minkowski sum and
$\operatorname{supp}\widehat A$ denotes the frequency indices at which at
least one matrix entry of $\widehat A$ is nonzero.

\noindent\emph{Derivation.}
Termwise differentiation and multiplication first give
\begin{equation}
\label{eq:fourier_flux}
A\nabla u
=
\sum_{\ba,\bk}
\mathrm i\widehat A_{\ba}\bk\,\widehat u_{\bk}
e^{\mathrm i(\ba+\bk)\cdot\bx}.
\end{equation}
Applying $-\nabla\cdot$ contributes the factor
$\boldsymbol n^T\widehat A_{\ba}\bk$ at
$\boldsymbol n=\ba+\bk$; the product $qu$ obeys the same convolution-index
rule and contributes $\widehat q_{\ba}\widehat u_{\bk}$. This proves
Eq.~\eqref{eq:fourier_coupling}, and the support inclusion follows
immediately.

For $\mathcal Lu=f$, Eq.~\eqref{eq:fourier_coupling} shows that a forcing
mode can be assembled only through sums of coefficient and solution modes.
Equivalently, a detected forcing mode $\boldsymbol n$ and coefficient mode
$\ba$ suggest the one-step solution-mode candidate
$\bk=\boldsymbol n-\ba$. This provides an operator-based explanation for
organizing detected frequencies into coupled families. For real-valued data,
conjugate symmetry makes a folded representation natural. Because our detector
further folds frequency indices componentwise and hence discards their orthant
labels, it retains all componentwise sum--difference combinations compatible
with the folded representatives; this conservative closure gives
Eq.~\eqref{eq:family_targets}. Cosine and sine transforms yield the analogous
product-to-sum coupling when they are used to respect nonperiodic boundary
conditions. The proposition motivates an operator-informed spectral prior,
not an inverse theorem for recovering $\operatorname{supp}\widehat u$:
distinct convolution paths can overlap or cancel, so the spectra of $A$,
$q$, and $f$ do not determine the solution spectrum uniquely.

For the source-seeded family construction, coefficient modes with folded power
at least $10^{-2}$ of the largest coefficient-mode power are processed in
decreasing power. A mode is retained in the coefficient generator set
$\mathcal G_A$ unless it is a componentwise folded sum--difference of two
previously retained generators. This greedy nonredundant construction keeps
the dominant coefficient frequencies needed for the one-step coupling while
removing algebraically generated repetitions.

Motivated by the operator-induced coupling above, we associate a conservative 
one-step target set with each high-frequency center accepted by the construction 
below. Since $q$ is zero or constant in the present setting,
$\operatorname{supp}\widehat q\subseteq\{\boldsymbol 0\}$; the reaction term
therefore preserves the center frequency and introduces no additional shifted
targets. Hence, the nontrivial generators are supplied by $A$. For an accepted
center $\bc_r$, define
\begin{equation}
\label{eq:family_targets}
\mathcal T_r
=
\{\bc_r\}
\cup
\left\{
\left|
\bc_r+\boldsymbol{\sigma}\odot\ba
\right|:
\ba\in\mathcal G_A,\;
\boldsymbol{\sigma}\in\{-1,1\}^{d}
\right\},
\end{equation}
where the absolute value is taken componentwise. This construction retains
the center and all folded one-step sum--difference locations admitted by the
coefficient generators. All frequencies in $\mathcal G_A$, $\mathcal T_r$,
and the spectral families below use the same angular-frequency coordinates as
$\bk$.

Let $\bh_r^{(0)}$ denote the detector-specified baseline half-width associated
with $\bc_r$. Here $\bc_0$ is the low-band representative selected above. For
the reported Fourier detectors, the low-frequency group uses
$(\bh_0^{(0)})_i=\max\{\pi,0.15(\bc_0)_i\}$. An accepted high-frequency center
uses $h_r^{(0)}=\max\{2\pi,0.04(\bc_r)_1\}$ in one dimension and
$\bh_r^{(0)}=(\max\{2\pi,0.04(\bc_r)_1\},
\max\{\pi,0.15(\bc_r)_2\})$ in two dimensions. Define the normalized distance
and provisional family by
\begin{equation}
\label{eq:family_band}
\begin{aligned}
d_r(\bk)
&=
\min_{\bt\in\mathcal T_r}
\max_{1\leq i\leq d}
\frac{|k_i-t_i|}{(\bh_r^{(0)})_i},\\
\widetilde{\mathcal B}_r
&=
\{\bk\in\mathcal H:d_r(\bk)\leq 1\}.
\end{aligned}
\end{equation}
High-pool candidates are processed in decreasing spectral score. A candidate
outside all provisional families generated by previously accepted centers is
accepted as a new center. A covered candidate is redundant only as an
independent center; its spectral bin remains eligible for assignment to the
family that covers it. Thus, a coefficient-induced sideband already explained
by an accepted family does not create an additional feature group.

After all centers have been accepted, a bin covered by several provisional
families is assigned by lexicographically minimizing its normalized distance
$d_r(\bk)$, its center distance $\|\bk-\bc_r\|_2$, and the center's acceptance
index. Let $\mathcal B_r$ denote the bins assigned to family $r$. The sets
$\{\mathcal B_r\}$ are therefore pairwise disjoint subsets of $\mathcal H$.
Uncovered bins remain unassigned and contribute to the uncovered
high-frequency spectral fraction, so $\bigcup_r\mathcal B_r$ need not exhaust
$\mathcal H$.

The baseline half-widths used for family construction and spectral-score
accounting are fixed by the detector and are not selected by residual
validation. After the families have been ranked and $K$ has been fixed by
Eq.~\eqref{eq:tau_k}, the retained high-frequency families are relabeled by
$\ell=1,\ldots,K$, with inherited baseline widths $\bh_\ell^{(0)}$; $\ell=0$
denotes the low-frequency sine group. Bandwidth screening tests prescribed
multiples of these baselines without changing the centers, detected families,
their ranking, or $K$.

For the Fourier-based examples, let
\begin{equation}
\label{eq:high_power}
P_{\rm high}(\bk)
=
P_{\rm joint}(\bk),
\qquad
\bk\in\mathcal H,
\end{equation}
denote the joint spectral power restricted to the retained
high-frequency set.
The spectral contribution of the $r$-th family is defined as
\begin{equation}
\label{eq:spectral_coverage}
e_r^{\rm spec}
=
\frac{
\displaystyle
\sum_{\bk\in\mathcal B_r}
P_{\rm high}(\bk)
}{
\displaystyle
\sum_{\bk\in\mathcal H}
P_{\rm high}(\bk)
}.
\end{equation}

Let $N_{\rm fam}$ denote the number of nonempty high-frequency
families obtained after spectral filtering, generator grouping, and
bin assignment. The detected families are ranked according to
their captured spectral-score mass. Denote the corresponding ordering by
$\pi(1),\ldots,\pi(N_{\rm fam})$, where
\[
e_{\pi(1)}^{\rm spec}
\geq
e_{\pi(2)}^{\rm spec}
\geq
\cdots
\geq
e_{\pi(N_{\rm fam})}^{\rm spec}.
\]
The cumulative spectral coverage is then
\begin{equation}
\label{eq:cumulative_coverage}
\mathcal E_k
=
\sum_{j=1}^{k}
e_{\pi(j)}^{\rm spec},
\qquad
k=1,\ldots,N_{\rm fam}.
\end{equation}

The number of retained high-frequency groups is determined by the
prescribed spectral-coverage tolerance $\tau_{\rm spec}$:
\begin{equation}
\label{eq:tau_k}
K=
\begin{cases}
0,
& N_{\rm fam}=0,\\[1mm]
\displaystyle
\min
\left\{
k\in\{1,\ldots,N_{\rm fam}\}:
\mathcal E_k\geq\tau_{\rm spec}
\right\},
&
\mathcal E_{N_{\rm fam}}\geq\tau_{\rm spec},\\[3mm]
N_{\rm fam},
&
\mathcal E_{N_{\rm fam}}<\tau_{\rm spec}.
\end{cases}
\end{equation}

If $N_{\rm fam}\geq1$ and all detected families together cannot
reach the prescribed coverage tolerance, all detected families are retained
and the remaining uncovered high-frequency fraction is reported as
\begin{equation}
\label{eq:uncovered_fraction}
\delta_{\rm unc}
=
1-\mathcal E_{N_{\rm fam}} .
\end{equation}
Unless otherwise stated, we use
$\tau_{\rm spec}=0.90$. The tolerance is specified before residual
validation and determines the amount of detected high-frequency
spectral content retained in the randomized trial space.

The source-seeded construction above presumes that the source provides at
least one significant nonzero mode. When no such mode remains after centering
and spectral filtering, no oscillatory forcing mode $\boldsymbol n$ is
available to anchor $\bk=\boldsymbol n-\ba$. The constant mode
$\boldsymbol n=\boldsymbol 0$ is not a usable diffusion seed either, because
the factor $\boldsymbol n^T\widehat A_{\ba}\bk$ in
Eq.~\eqref{eq:fourier_coupling} then vanishes. In this special information
state, we construct a coefficient-carrier fallback from the same centered and
folded spectrum of the known coefficient. This branch uses only $A$ and
provides a conservative spectral scaffold for the randomized trial space; it
does not claim to reconstruct the unknown solution spectrum.

{
Let $\boldsymbol p=(p_1,\ldots,p_d)\in\mathcal I_A\subset\mathbb N_0^d$ denote a
bin in the finite folded coefficient-transform grid. Its angular-frequency
coordinate is
\[
\boldsymbol\omega_{\boldsymbol p}
=(2\pi p_1/L_1,\ldots,2\pi p_d/L_d),
\]
where $L_i$ is the side length in the $i$-th coordinate. Let
$P_A(\boldsymbol p)$ be the folded coefficient power at
this bin, summed over the analyzed coefficient components when needed. For a
fixed index-space cutoff $p_{\rm cut}^{A}$, define the following quantities
provided that the first set is nonempty and contains a positive-power bin:
\begin{equation}
\label{eq:coefficient_carrier_initialization}
\begin{aligned}
\mathcal N_A
&=
\{\boldsymbol p\in\mathcal I_A\setminus\{\boldsymbol 0\}:
\|\boldsymbol p\|_2\ge p_{\rm cut}^{A}\},\\
P_A^{\max}
&=
\max_{\boldsymbol p\in\mathcal N_A}P_A(\boldsymbol p),\\
m_i^\star
&=
\min\left\{
m\ge1:
m\boldsymbol e_i\in\mathcal N_A,\quad
P_A(m\boldsymbol e_i)\ge\tau_A P_A^{\max}
\right\}.
\end{aligned}
\end{equation}
If $\mathcal N_A$ is empty or $P_A^{\max}=0$, the fallback returns $K=0$ and
the directional-carrier rule is not invoked.
Here $\|\boldsymbol p\|_2$ is the Euclidean norm in transform-index
coordinates and $\boldsymbol e_i$ is the $i$-th coordinate unit vector. For
each coordinate for which the last set in
Eq.~\eqref{eq:coefficient_carrier_initialization} is nonempty,
$m_i^\star\boldsymbol e_i$ is retained as a fundamental directional-carrier
bin. These bins are inserted in coordinate order. The remaining bins in
$\mathcal N_A$ are visited in decreasing $P_A$ and accepted only when their
Euclidean distance in folded transform-index coordinates from every accepted
bin exceeds the fixed radius $R_{\rm nms}^{\rm idx}$; ties are resolved
lexicographically. Let $\boldsymbol p_1,\ldots,\boldsymbol p_{N_A^{\rm car}}$
be the resulting ordered bins and
$\bc_j=\boldsymbol\omega_{\boldsymbol p_j}$ their angular-frequency centers.
For $K\leq N_A^{\rm car}$, their cumulative coefficient-peak mass is
\begin{equation}
\label{eq:coefficient_carrier_mass}
\mathcal E_K^{A}
=
\frac{\displaystyle\sum_{j=1}^{K}P_A(\boldsymbol p_j)}
{\displaystyle\sum_{\boldsymbol p\in\mathcal N_A}
P_A(\boldsymbol p)}.
\end{equation}
The smallest $K$ attaining a prescribed coefficient-mass level may be used as
a stopping point. If the prescribed level is not attained, all
$N_A^{\rm car}$ accepted centers are retained. Alternatively, a sequence of $K$ values may be prescribed
to study progressive coefficient-spectrum enrichment. Thus,
$\mathcal E_K^{A}$ measures selected coefficient-peak mass and is distinct
from the source-seeded operator-family coverage in
Eqs.~\eqref{eq:spectral_coverage}--\eqref{eq:tau_k}.
}

For source-seeded problems on other geometries, the same
spectral-coverage principle is used with a representation compatible with the
corresponding coefficient, source terms, and boundary conditions. The
concrete transforms and detector settings are specified with the numerical
experiments.

For tensorized high-dimensional problems, operator-aware filtering is
applied to the coordinate-wise spectra before the coverage rule.
Coefficient-induced source sidebands are removed, and the remaining
high-frequency families, if any, are selected using the same
spectral-coverage criterion. 
The coefficient is analyzed in a cosine basis and the source term is
analyzed in a Dirichlet sine basis. Let $m_i$ denote the lowest
significant source-mode index in coordinate $i$, which is used as the
detected base source mode in the sideband test for that coordinate.
In the spectral representation of the variable-coefficient operator,
coefficient modes couple this base mode to corresponding
sum--difference locations. Accordingly, a source-mode index
$n$ is regarded as explained by a significant coefficient-mode index
$a$ when
\begin{equation}
\label{eq:sideband}
{
n\in\{a+m_i,\,|a-m_i|\}\cap\mathbb N_0 .
}
\end{equation}
Here $n$ and $a$ denote nonnegative source and coefficient mode indices in the same coordinate direction; the two alternatives explicitly include both the sum and folded difference sidebands. Such explained modes are not introduced as new
high-frequency groups. Only significant source modes that cannot be
explained by these coefficient-induced shifts define additional
groups. If no such mode remains, no high-frequency group is introduced
and $K=0$.

After the number of high-frequency groups and their spectral centers
have been determined, the corresponding distribution parameters can
optionally be screened or subjected to reduced
distribution-parameter adaptation. For bandwidth screening, a small
prescribed set of candidate bandwidths is evaluated using an
independent residual-validation set. For further adaptation, a
reduced bilevel distribution-parameter adaptation procedure adjusts only the low-dimensional
distribution parameters while eliminating the linear output
coefficients through the associated least-squares solve. The random
realization of the hidden features remains fixed during this process.
More precisely, these group-level parameters consist of the
componentwise scales of all feature groups together with the componentwise
centers of the oscillatory sine groups; the feature-level random draws and
linear output coefficients are not included in this parameter set.

With the fixed random realization suppressed in the notation, let
$\mathsf D_\rho$ denote the diagonal column-scaling matrix associated
with the training system. A reduced distribution-parameter
adaptation problem can be written
as
{
\begin{equation}
\label{eq:varpro}
\begin{aligned}
\min_{\rho\in\mathcal R_{\rm adm}}\quad&
\mathcal J_{\rm val}
\left(
\rho,
\mathsf D_\rho^{-1}\by_\lambda(\rho)
\right),
\\
\by_\lambda(\rho)
={}&
\arg\min_{\by}
\left\|
\mathsf M_{\rm tr}(\rho)
\mathsf D_\rho^{-1}\by
-
\bb_{\rm tr}(\rho)
\right\|_2^2
+
\lambda\|\by\|_2^2 .
\end{aligned}
\end{equation}
}
Here $(\mathsf M_{\rm tr}(\rho),\bb_{\rm tr}(\rho))$ is the
normalized training system, whereas $\mathcal J_{\rm val}$ is assembled from
independent validation residual blocks.

Here $\mathcal R_{\rm adm}$ enforces positive scales and
transform-resolvable centers; Generic initialization uses the corresponding
domain-and-discretization frequency box. The outer search returns a feasible
problem-adapted distribution. Because its inner coefficients minimize the
training residual whereas the outer parameters minimize an independent
validation residual, Eq.~\eqref{eq:varpro} is a reduced bilevel problem rather
than classical variable projection.

The validation objective is evaluated using independent
PDE, physical-boundary, and, when applicable, interface residuals. The ridge term acts on the column-scaled inner variable $\by$ and is
used only to stabilize the low-dimensional distribution search.
Once the feature distribution has been selected, the final
approximation is recomputed from the complete unregularized linear
least-squares system.

\subsection{SL-MsRaNN collocation method}
\label{sec:cm}

For a fixed random realization and selected distribution parameters
$\rho$, let $\mathcal V_\rho$ denote the resulting structured
randomized trial space. Let
$\mathcal P_i\subset\Omega$ and
$\mathcal P_b\subset\partial\Omega$
be the interior and boundary point sets, respectively. For the
differential operator
\[
\mathcal L v
=
-\nabla\!\cdot(A\nabla v)+qv,
\]
define the collocation matrices by
\[
(\mathsf L_\rho)_{ij}
=
(\mathcal L\phi_j)(\bx_i),
\qquad
\bx_i\in\mathcal P_i,
\]
and
\[
(\mathsf B_\rho)_{ij}
=
\phi_j(\bx_i^b),
\qquad
\bx_i^b\in\mathcal P_b,
\]
where $\{\phi_j\}$ are the randomized features spanning
$\mathcal V_\rho$.

SL-MsRaNN-CM determines the output coefficients from the normalized
least-squares problem
\begin{equation}
\label{eq:cm}
\min_{\balpha}
\left\|
\begin{bmatrix}
\mathsf W_{\rm pde}\mathsf L_\rho\\
\sqrt{\gamma_{\rm bd}}\,
\mathsf W_{\rm bd}\mathsf B_\rho
\end{bmatrix}
\balpha
-
\begin{bmatrix}
\mathsf W_{\rm pde}\boldsymbol f\\
\sqrt{\gamma_{\rm bd}}\,
\mathsf W_{\rm bd}\boldsymbol g
\end{bmatrix}
\right\|_2 ,
\end{equation}
where $\boldsymbol f$ and $\boldsymbol g$ are the sampled source and
boundary data. The matrices $\mathsf W_{\rm pde}$ and
$\mathsf W_{\rm bd}$ are fixed residual-normalization matrices used to
balance the discrete PDE and boundary residual blocks. For example,
when uniform sampling is employed, they reduce to scalar multiples of the identity determined by the corresponding block sizes. The parameter $\gamma_{\rm bd}$ controls the relative
weight of the boundary residual with respect to the PDE residual.

In the reported one-, two-, and three-dimensional CM systems, the PDE block
is normalized by the discrete $\ell^2$ norm of its sampled right-hand side;
the eight-dimensional tensor CM uses the square root of the number of
interior rows. Uniform boundary and interface blocks use their row counts,
whereas GM uses the corresponding normalized quadrature measures.

All feature derivatives entering $\mathsf L_\rho$ are evaluated
analytically. Since CM requires only pointwise evaluations of the
differential operator and boundary traces, it is particularly
convenient when accurate volume integration is expensive, as in
high-dimensional or geometrically complicated domains.

When spatial decomposition is employed, independent local trial spaces
are coupled across artificial interfaces. For neighboring subdomains
$\Omega_s$ and $\Omega_t$, let $\boldsymbol n_{st}$ denote the unit
normal directed from $\Omega_s$ to $\Omega_t$. The imposed transmission
conditions are
\begin{equation}
\label{eq:interfaces}
u_\rho^{(s)}-u_\rho^{(t)}=0,
\qquad
\boldsymbol n_{st}\cdot
\left(
A_s\nabla u_\rho^{(s)}
-
A_t\nabla u_\rho^{(t)}
\right)=0 .
\end{equation}
The solution-continuity and flux-continuity residuals are normalized
separately and appended to the least-squares system with the prescribed
interface weight $\gamma_{\rm int}$.

\subsection{SL-MsRaNN Galerkin method}
\label{sec:gm}

SL-MsRaNN-GM is a local Galerkin weighted-residual realization of the same structured randomized trial space, embedded in a global least-squares system. The randomized trial space is also used as the local test space. The resulting Galerkin residual equations are embedded in the same global least-squares framework used to enforce the physical-boundary and, when applicable, interface conditions. On a subdomain
$\Omega_s$, let
$\{\phi_j^{(s)}\}$ denote the local randomized basis. Testing the PDE
with $\phi_i^{(s)}$ and integrating the diffusion term by parts gives
the local Galerkin matrix
\begin{align}
P_{ij}^{(s)}
={}&
\int_{\Omega_s}
\bigl(A\nabla\phi_j^{(s)}\bigr)
\cdot
\nabla\phi_i^{(s)}
\,d\bx
+
\int_{\Omega_s}
q\phi_j^{(s)}\phi_i^{(s)}
\,d\bx
\nonumber\\
&-
\int_{\partial\Omega_s}
\bigl(
A\nabla\phi_j^{(s)}
\cdot\boldsymbol n_s
\bigr)
\phi_i^{(s)}
\,ds,
\end{align}
with the corresponding right-hand side
\begin{equation}
b_i^{(s)}
=
\int_{\Omega_s}
f\phi_i^{(s)}
\,d\bx .
\end{equation}

The boundary-flux term is retained because the randomized test
functions are not constrained to vanish on
$\partial\Omega_s$. Physical boundary conditions are imposed
separately through normalized boundary-residual blocks. When a
disjoint spatial partition is used, the interface conditions in
Eq.~\eqref{eq:interfaces} are likewise imposed through separately
normalized residual blocks. The local Galerkin blocks together with
these boundary and, when applicable, interface blocks form the global
linear least-squares system.

Thus, SL-MsRaNN-CM and SL-MsRaNN-GM use the same spectrally localized
randomized trial-space construction. They differ in the discretization
of the PDE equation: CM evaluates the strong differential operator at
collocation points, whereas GM forms local integration-by-parts
Galerkin blocks.

\subsection{Shared algebraic structure and discretization choice}
\label{sec:shared_algebra}

For a fixed random realization and feature distribution $\rho$, both
CM and GM reduce to a linear least-squares problem of the form
\begin{equation}
\balpha^*
=
\arg\min_{\balpha\in\R^M}
\left\|
\mathsf M_\rho\balpha
-
\bb_\rho
\right\|_2 .
\end{equation}
The principal algebraic difference between the two discretizations lies
in the construction of the PDE block. CM evaluates the strong
differential operator at collocation points, whereas GM forms local
trial--test blocks through numerical integration after integration by
parts. The notation $\bb_\rho$ allows the right-hand side to depend on
the feature distribution, as occurs in GM because the randomized test
functions vary with $\rho$.

Before the final solve, the columns of the assembled linear system are
scaled. Define
\begin{equation}
\label{eq:column_norm}
d_j(\rho)
=
\max
\left\{
\|(\mathsf M_\rho)_{:,j}\|_2,
\varepsilon_{\rm col}
\right\},
\qquad
\mathsf D_\rho
=
\operatorname{diag}
\bigl(
d_1(\rho),\ldots,d_M(\rho)
\bigr),
\end{equation}
where $\varepsilon_{\rm col}>0$ safeguards against vanishing
columns. The scaled least-squares problem is
\begin{equation}
\label{eq:column_scaling}
\by^*
=
\arg\min_{\by}
\left\|
\mathsf M_\rho
\mathsf D_\rho^{-1}\by
-
\bb_\rho
\right\|_2,
\qquad
\balpha^*
=
\mathsf D_\rho^{-1}\by^* .
\end{equation}
Since $\mathsf D_\rho$ is nonsingular, the scaling does not alter the
trial space or the attainable least-squares residual. Its purpose is
to reduce disparities among matrix columns caused by differential
operators and heterogeneous feature amplitudes. All reported final
approximations are obtained from the column-scaled system without ridge
regularization. The reported final systems use CPU float64
SVD-based least-squares solves. For these solves,
$\varepsilon_{\rm col}$ is the float64 machine precision.

CM avoids volume integration and is natural for geometrically complicated or
high-dimensional settings; GM is useful when reliable local quadrature is
available. Either discretization can use spatial decomposition while sharing
the same trial-space construction and final least-squares algebra.

\begin{algorithm}[H]
\caption{Operator-informed construction and solution workflow}
\label{alg:slmsrann_compact}
\begin{algorithmic}[1]
\REQUIRE Known coefficient and source fields; problem-compatible transform;
$N_w$, $\tau_{\rm spec}$, CM or GM discretization; independent validation
data if screening or distribution-parameter adaptation is used
\STATE Form the normalized spectral score and identify the
low-frequency region, coefficient generators, and significant high-frequency
candidates.
\STATE {If nonzero source modes are available, use
Eq.~\eqref{eq:fourier_coupling}, or the corresponding product-to-sum rule, to
organize candidates into disjoint operator-coupled families. Otherwise,
construct coefficient-carrier centers from the known coefficient spectrum.}
\STATE {Rank the resulting spectral groups by the applicable
cumulative spectral mass, determine or prescribe $K$ as stated for the
experiment, construct the baseline $2{:}1{:}K$ distribution, and sample one
fixed random-feature realization.}
\STATE If screening is used, select a bandwidth multiplier by independent
residual validation while holding $K$, the centers, and the random draws fixed.
\STATE If distribution-parameter adaptation is used, approximately solve Eq.~\eqref{eq:varpro} over
$\mathcal R_{\rm adm}$ for only the group-level distribution parameters.
\STATE Assemble the normalized CM or GM system, define and apply the column
scaling by Eqs.~\eqref{eq:column_norm}--\eqref{eq:column_scaling}, and solve the final unregularized least-squares
problem for $\balpha$.
\ENSURE The SL-MsRaNN approximation defined by the selected trial-space
distribution and final output coefficients
\end{algorithmic}
\end{algorithm}

\section{Numerical experiments}
\label{sec:experiments}

We distinguish capacity studies from PDE-informed studies. A capacity study
prescribes the feature-distribution parameters from the manufactured exact
solution solely to test the approximation capacity of the trial space and the
CM or GM discretization; it does not test the detector. A PDE-informed study
instead constructs its distribution from the available coefficient and source
terms, with $\tau_{\rm spec}=0.90$ unless stated otherwise.
Because the constant source in
Example~\ref{sec:two_d_nonmanufactured} has no nonzero source-side spectral
seed, that example uses the coefficient-carrier branch and prescribes a
sequence of $K$ values to study spectral enrichment. Example~\ref{sec:eight_d_tensor} returns $K=0$
after operator-induced sidebands have been removed.

Bandwidth screening is applied only after $K$ and the centers are
fixed. For each realization, the multipliers
$\mathcal S_{\rm bw}=\{0.75,1.0,1.5\}$ generate
\begin{equation}
\label{eq:bandwidth_screen}
\br_{\ell,s}^{(0)}=s\bh_\ell^{(0)},
\qquad \ell=0,\ldots,K,
\qquad s\in\mathcal S_{\rm bw},
\end{equation}
where $\bh_\ell^{(0)}$ is the inherited baseline half-width and all
centers and remaining parameters stay fixed. Let $\rho_s$ contain these
candidate spreads and $\mathsf D_s:=\mathsf D_{\rho_s}$. Screening and the
initialization of any subsequent adaptation are defined by
\begin{equation}
\label{eq:screen_selection}
\begin{aligned}
\by_\lambda(s)
&=\arg\min_{\by}
\left\|
\mathsf M_{\rm tr}(\rho_s)\mathsf D_s^{-1}\by
-\bb_{\rm tr}(\rho_s)
\right\|_2^2
+\lambda\|\by\|_2^2,\\
s_\star
&=\arg\min_{s\in\mathcal S_{\rm bw}}
\mathcal J_{\rm val}
\left(\rho_s,\mathsf D_s^{-1}\by_\lambda(s)\right),
\qquad \lambda=10^{-8},\\
\br_\ell^{(0)}
&=\br_{\ell,s_\star}^{(0)}
=s_\star\bh_\ell^{(0)},
\qquad \ell=0,\ldots,K.
\end{aligned}
\end{equation}

$\mathcal J_{\rm val}$ is a fixed weighted sum of normalized independent PDE,
physical-boundary, and, when applicable, interface validation residuals. The
smallest validation objective selects the bandwidth; exact-solution errors do
not enter this choice, and screening changes neither $K$ nor the centers.

Matched Generic controls isolate the role of problem-specific spectral
placement. They retain the same $K$, $2{:}1{:}K$ architecture, feature budget,
PDE discretization, and parent seed as the matched SL-MsRaNN configuration, but
their initialization uses no coefficient, source, or solution spectrum. The
two $\tanh$ groups have componentwise scales $2$ and $2\pi$. Each of the
$K+1$ sine groups is initialized independently from the same broad prior. For
sine group $g$, its center, isotropic scale, and individual feature frequencies
are generated by
\begin{equation}
\label{eq:generic_prior}
\begin{aligned}
\bc_g&=R_g\boldsymbol d_g,
&R_g&\sim\operatorname{LogUniform}
\left(2\pi,0.9\omega_{\rm safe}^{\min}\right),\\
h_g&=\operatorname{clip}
\left(\beta_gR_g,\frac{\pi}{2},\frac14\omega_{\rm safe}^{\min}\right),
&\beta_g&\sim\operatorname{LogUniform}(0.05,0.30),\\
\bw_{g,j}&=\bs_{g,j}\odot\bc_g+h_g\bxi_{g,j},
&\bs_{g,j}&\in\{-1,1\}^d,
\quad \bxi_{g,j}\sim\mathcal U(-1,1)^d.
\end{aligned}
\end{equation}
Here $\boldsymbol d_g$ is a random positive-orthant unit direction,
$\omega_{{\rm safe},i}=0.75\pi/h_i$, where $h_i$ is the
componentwise spacing associated with the CM collocation or GM test
resolution, and $\omega_{\rm safe}^{\min}=\min_i\omega_{{\rm safe},i}$.
The feature-specific signs recover all orthants. Within each
attempt, all random draws and phases remain fixed. Thus Generic retains a broad
resolution-compatible frequency range while withholding problem-specific
spectral placement.

When applied, distribution-parameter adaptation varies only group-level scales
and sine centers while keeping $K$, the architecture, the random draws, and the
PDE discretization fixed; no global optimality is claimed.

In the reported experiments, Eq.~\eqref{eq:varpro} is
approximately solved by a bound-preserving BFGS search initialized from the
screened or otherwise selected baseline distribution. PDE-informed adaptation
uses $\lambda=10^{-8}$. Generic adaptation uses the ridge-continuation sequence
$10^{-6},10^{-8},10^{-10},10^{-12}$, with the distribution passed from one
stage to the next. The normalized PDE, physical-boundary, and interface
validation blocks have unit weights before absent blocks are omitted. These
choices specify the reported numerical protocol without asserting that the
returned distribution is globally optimal.

A full-bank restart is used only for Generic + restarted adaptation. Each
attempt resamples the Generic feature bank and its initialization; the attempt
budget is four in the one- and two-dimensional experiments and six in the
three-dimensional experiment. Attempts stop at the first one whose normalized
validation residual is at most $10^{-2}$ and whose relative training residual
is at most $5\times10^{-2}$; if none passes, the smallest validation objective
is selected, with the training residual used to break ties. PDE-informed
configurations never restart. The unadapted and restarted results are matched
by parent seed, but the selected restarted result may come from a resampled
bank. Consequently, this comparison evaluates the complete
validation-selected restarted-adaptation protocol, not a same-bank
before--after update.

Except in the solution-informed capacity studies, exact solutions,
when available, are used only for a posteriori error evaluation.
In particular, they are not used for PDE-informed spectral detection,
bandwidth screening, distribution-parameter adaptation, or selection of $K$.

The primary metrics are
\begin{equation}
e_{L^2}=\frac{\|u-u_\rho\|_{L^2(\Omega)}}{\|u\|_{L^2(\Omega)}},
\qquad
e_{H^1}=\frac{\|u-u_\rho\|_{H^1(\Omega)}}{\|u\|_{H^1(\Omega)}}.
\end{equation}
When no analytic solution is available, a high-resolution
numerical solution provides the error reference. Training, validation, and
report sets are independent unless deterministic quadrature is stated.
Final normalized and column-scaled least-squares systems are unregularized;
ridge stabilization is confined to optional screening and adaptation.

Unless otherwise stated, randomized statistics use 11 consecutive
feature seeds. Captions identify componentwise medians or the median-ranked
realization; the latter is the sixth run ordered by $e_{L^2}$, with every
reported quantity taken from that run.

Runs used a MacBook Pro with an 8-core Apple M1 Pro CPU and
16 GB memory, without GPU acceleration. Timings exclude report-only error
evaluation and support within-method comparisons.

The experiments isolate capacity, spectral placement and
coverage, within-family feature density, spatial localization, and optional
distribution adaptation within matched settings.

\subsection{One-dimensional three-scale problem}
\label{sec:one_d_problem}

On $\Omega=(0,1)$ we solve
\begin{equation}
 -\frac{d}{dx}\left(A(x)\frac{du}{dx}\right)=f,\qquad u(0)=u(1)=0,
\end{equation}
with
\begin{align}
 A(x)&=\bigl(2+\cos(2\pi x/0.1)\bigr)\bigl(2+\cos(2\pi x/0.01)\bigr),\\
 u(x)&=x-x^2+\frac{0.1}{4\pi}\sin(2\pi x/0.1)+\frac{0.01}{4\pi}\sin(2\pi x/0.01),
\end{align}
and analytic $f=-(A'u'+Au'')$. CM and GM use the same PDE-informed detector, with
$\tau_{\rm spec}=0.90$. After removing coefficient combination harmonics, the
coefficient generator modes are $10$ and $100$ cycles per unit length. The highest-ranked spectral family
 captures $\mathcal E_1=0.813946$ of the
high-frequency joint PDE spectrum, while two families capture
$\mathcal E_2=0.975057$; hence~\eqref{eq:tau_k} returns $K=2$ and the formal
architecture is $2{:}1{:}2$. CM uses one global network, 800 fixed shifted-grid
interior points, 800 independent validation points, $N_w=40$ features per
group, and $\gamma_{\rm bd}=10$. GM uses eight equal subdomains, $N_w=60$ per
group, 80 composite cells per subdomain with seven-point Gauss quadrature,
$\gamma_{\rm bd}=10$, and $\gamma_{\rm int}=100$. For both CM and GM, the
bandwidth is selected independently for each realization by the common screen
protocol specified at the beginning of this section.

The PDE families identify the low band $2\pi$ and the micro-scale bands
$20\pi$ and $200\pi$ without the manufactured solution. The interval
$0.813946<\tau_{\rm spec}\le0.975057$ preserves $K=2$, placing $0.90$ away
from either transition. Tables~\ref{tab:one_d_cm} and~\ref{tab:one_d_gm}
show that CM reaches its width plateau by $N_w=40$, whereas increasing the
GM partition from one to eight subdomains improves $e_{L^2}$ by over five
orders of magnitude at $N_w=60$; subsequent width growth gives a smaller
consistent gain. Spatial localization therefore reduces the local
approximation burden, while spectral localization places the oscillatory
features within each local space.

\begin{figure}[htbp]
\centering
\begin{subfigure}{0.32\textwidth}\includegraphics[width=\linewidth]{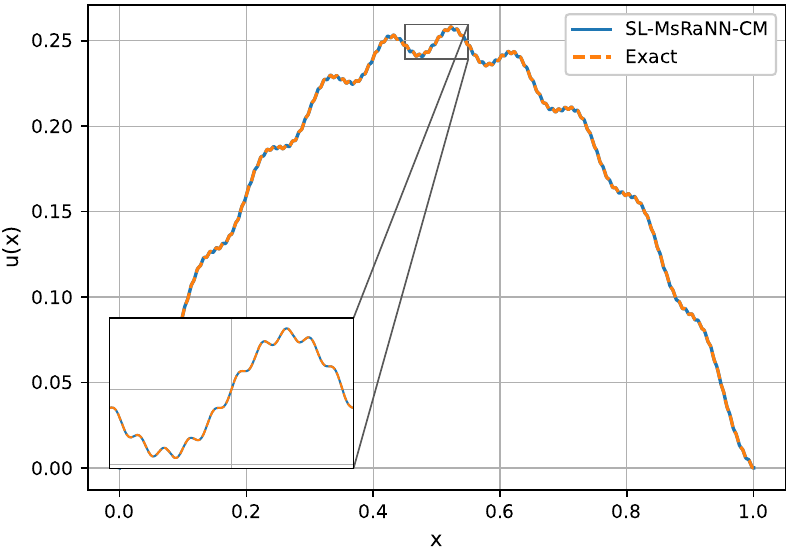}\caption{Solution}\end{subfigure}\hfill
\begin{subfigure}{0.32\textwidth}\includegraphics[width=\linewidth]{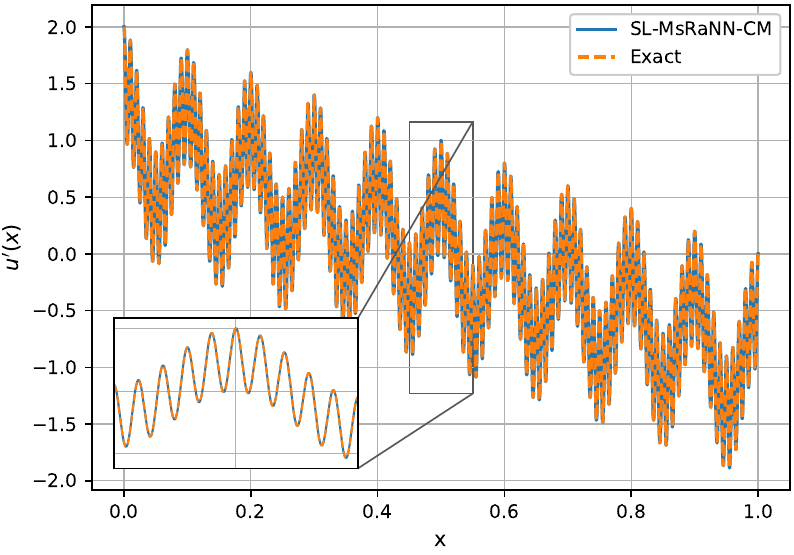}\caption{Derivative}\end{subfigure}\hfill
\begin{subfigure}{0.32\textwidth}\includegraphics[width=\linewidth]{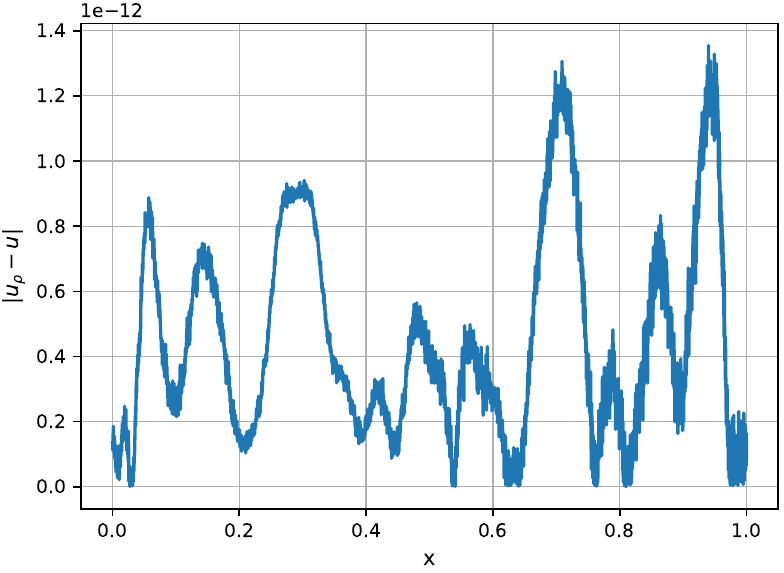}\caption{Absolute error}\end{subfigure}
\caption{Example~\ref{sec:one_d_problem}: PDE-informed SL-MsRaNN-CM for the one-dimensional problem. The derivative panel is a stringent check because differentiation amplifies the micro-scale oscillations}
\label{fig:one_d_fields}
\end{figure}

\begin{figure}[htbp]
\centering
\begin{subfigure}{0.44\textwidth}\includegraphics[width=\linewidth]{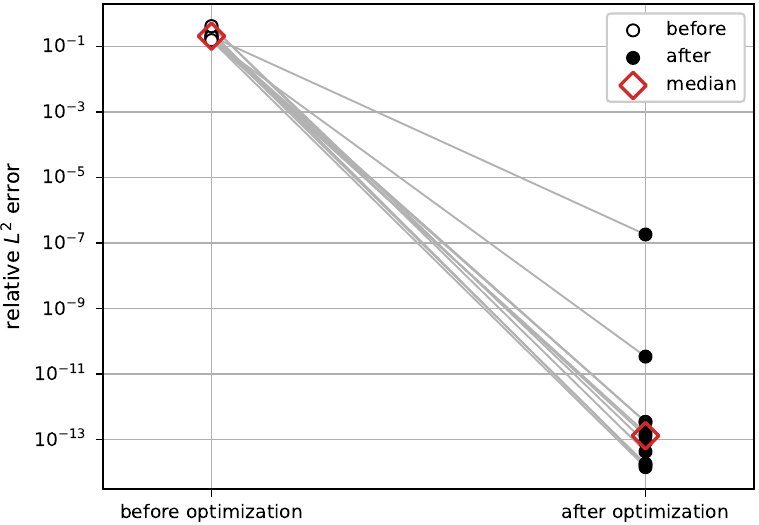}\caption{SL-MsRaNN-CM}\end{subfigure}\hspace{0.035\textwidth}
\begin{subfigure}{0.44\textwidth}\includegraphics[width=\linewidth]{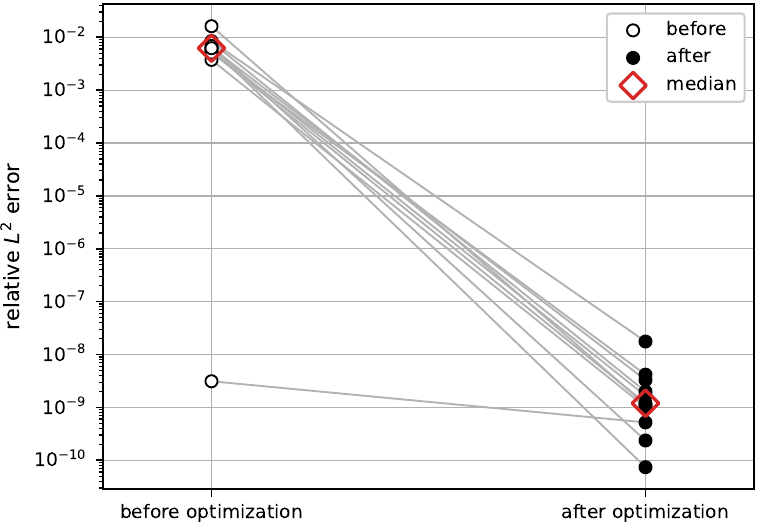}\caption{SL-MsRaNN-GM}\end{subfigure}
\caption{Example~\ref{sec:one_d_problem}: Parent-seed-matched
relative $L^2$ errors for the unadapted Generic bank and the
validation-selected restarted-adaptation protocol. A selected restarted result
may come from a resampled bank, so a segment does not represent a same-bank
before--after update. Diamonds denote componentwise medians over 11 consecutive
parent seeds}
\label{fig:one_d_refinement}
\end{figure}

PDE-informed CM is already near its capacity level, while Generic with the
same feature budget does not resolve the two micro-scales. The complete
validation-selected restarted-adaptation protocol recovers a useful
problem-specific placement from the broad Generic prior. PDE-informed GM is
likewise near the observed plateau and is used without adaptation as the
default. 
Figure~\ref{fig:one_d_fields} shows the resolved solution,
derivative, and pointwise error, while
Figure~\ref{fig:one_d_refinement} summarizes the parent-seed-matched Generic
and restarted-adaptation results.

\begin{table}[htbp]
\centering
\small
\resizebox{\textwidth}{!}{%
\begin{tabular}{llccc}
\toprule
Study & Configuration & $e_{L^2}$ & $e_{H^1}$ & Time (s)\\
\midrule
Capacity & $N_w=20$ & $1.969\times10^{-12}$ & $1.044\times10^{-11}$ & $0.008$\\
& $N_w=40$ & $7.994\times10^{-15}$ & $2.258\times10^{-14}$ & $0.010$\\
& $N_w=60$ & $7.547\times10^{-15}$ & $3.994\times10^{-14}$ & $0.032$\\
& $N_w=80$ & $5.135\times10^{-15}$ & $2.139\times10^{-14}$ & $0.054$\\
\midrule
Strategy & PDE-informed & $2.985\times10^{-12}$ & $2.498\times10^{-11}$ & $0.145$\\
& PDE-informed + distribution adaptation & $1.756\times10^{-12}$ & $7.585\times10^{-12}$ & $1.858$\\
& Generic & $2.068\times10^{-1}$ & $1.030\times10^{0}$ & $0.011$\\
& Generic + restarted adaptation & $1.296\times10^{-13}$ & $7.054\times10^{-13}$ & $6.099$\\
\bottomrule
\end{tabular}
}
\caption{Example~\ref{sec:one_d_problem}: SL-MsRaNN-CM results.
Capacity distributions are prescribed from the manufactured
exact solution; strategy rows use the
final $N_w=40$ setting. For each configuration, every reported
value comes from the median-ranked realization among 11 consecutive feature
seeds.}
\label{tab:one_d_cm}
\end{table}

\begin{table}[htbp]
\centering
\small
\resizebox{\textwidth}{!}{%
\begin{tabular}{llcc}
\toprule
Study & Configuration & $e_{L^2}$ & $e_{H^1}$\\
\midrule
Spatial localization ($N_w=60$) & 1 subdomain & $4.369\times10^{-4}$ & $8.076\times10^{-3}$\\
& 2 subdomains & $1.573\times10^{-7}$ & $3.957\times10^{-6}$\\
& 4 subdomains & $1.889\times10^{-8}$ & $5.068\times10^{-7}$\\
& 8 subdomains & $1.313\times10^{-9}$ & $5.533\times10^{-8}$\\
\midrule
Width (8 subdomains) & $N_w=20$ & $2.534\times10^{-9}$ & $7.226\times10^{-8}$\\
& $N_w=40$ & $2.010\times10^{-9}$ & $6.807\times10^{-8}$\\
& $N_w=60$ & $1.313\times10^{-9}$ & $5.533\times10^{-8}$\\
& $N_w=80$ & $1.217\times10^{-9}$ & $4.507\times10^{-8}$\\
\midrule
Strategy & PDE-informed & $1.470\times10^{-9}$ & $5.963\times10^{-8}$\\
& PDE-informed + distribution adaptation & $2.114\times10^{-9}$ & $1.312\times10^{-7}$\\
& Generic & $6.229\times10^{-3}$ & $4.590\times10^{-1}$\\
& Generic + restarted adaptation & $1.198\times10^{-9}$ & $9.295\times10^{-8}$\\
\bottomrule
\end{tabular}
}
\caption{Example~\ref{sec:one_d_problem}: SL-MsRaNN-GM results.
Capacity distributions are prescribed from the manufactured
exact solution. For each configuration, every reported value
comes from the median-ranked realization among 11 consecutive feature seeds.}
\label{tab:one_d_gm}
\end{table}

\subsection{Two-dimensional manufactured problem}
\label{sec:two_d_manufactured}

Let $\Omega=(0,1)^2$, $\epsilon=5\times10^{-2}$, and
\begin{equation}
 u=\sin(2\pi x_1)\sin(2\pi x_2)+\frac{\epsilon}{2}\cos(2\pi x_1)\sin(2\pi x_2)\sin(2\pi x_1/\epsilon).
\end{equation}
We solve $-\nabla\cdot(A\nabla u)=f$ with homogeneous Dirichlet data and
\begin{equation}
 A=\frac{1}{8\pi^2}\operatorname{diag}\left(2(2+\cos(2\pi x_1/\epsilon))^{-1},\;1+\tfrac12\cos(2\pi x_1/\epsilon)\right).
\end{equation}
The forcing is the analytically induced datum
$f=-\nabla\cdot(A\nabla u)$ for the prescribed $A$ and $u$.
Both methods use a $2\times2$ disjoint partition, a $2{:}1{:}2$ architecture, and $N_w=80$ features per group and subdomain. CM uses a density of 80 collocation points per unit length. GM uses 80 composite cells per unit length with Gauss order 7 for volume terms and order 6 for boundary-flux terms. Both use $\gamma_{\rm bd}=10$ and $\gamma_{\rm int}=100$; error quadrature uses 96 cells per unit length and Gauss order 5. For both discretizations, the bandwidth is selected realization by realization using the common screen protocol; the selected multiplier is not treated as a fixed problem parameter.

\begin{table}[!htbp]
\centering
\small
\renewcommand{\arraystretch}{0.92}
\resizebox{\textwidth}{!}{%
\begin{tabular}{llccc}
\toprule
Study & Configuration & $e_{L^2}$ & $e_{H^1}$ & Time (s)\\
\midrule
Capacity ($1\times1$) & $N_w=40$ & $9.029\times10^{-4}$ & $1.635\times10^{-3}$ & $0.128$\\
& $N_w=60$ & $1.041\times10^{-5}$ & $3.309\times10^{-5}$ & $0.198$\\
& $N_w=80$ & $3.850\times10^{-7}$ & $1.558\times10^{-6}$ & $0.309$\\
& $N_w=100$ & $1.605\times10^{-8}$ & $7.598\times10^{-8}$ & $0.407$\\
\midrule
Capacity ($2\times2$) & $N_w=40$ & $7.476\times10^{-6}$ & $1.703\times10^{-5}$ & $0.559$\\
& $N_w=60$ & $2.032\times10^{-7}$ & $1.734\times10^{-7}$ & $1.252$\\
& $N_w=80$ & $5.223\times10^{-9}$ & $3.770\times10^{-9}$ & $1.423$\\
& $N_w=100$ & $3.627\times10^{-11}$ & $7.921\times10^{-11}$ & $2.223$\\
\midrule
Strategy & PDE-informed & $1.745\times10^{-8}$ & $1.383\times10^{-8}$ & $2.956$\\
& PDE-informed + distribution adaptation & $1.391\times10^{-10}$ & $1.168\times10^{-10}$ & $47.356$\\
& Generic & $8.169\times10^{-1}$ & $8.269\times10^{-1}$ & $1.163$\\
& {Generic + restarted adaptation} & $4.326\times10^{-6}$ & $3.769\times10^{-6}$ & $75.825$\\
\bottomrule
\end{tabular}
}
\caption{Example~\ref{sec:two_d_manufactured}: SL-MsRaNN-CM results.
Capacity distributions are prescribed from the manufactured
exact solution; strategy rows use the
$2\times2$, $N_w=80$ setting. Error entries are componentwise medians
over 11 consecutive seeds.}
\label{tab:two_d_cm}
\end{table}

\begin{figure}[htbp]
\centering
\begin{subfigure}{0.41\textwidth}\includegraphics[width=\linewidth]{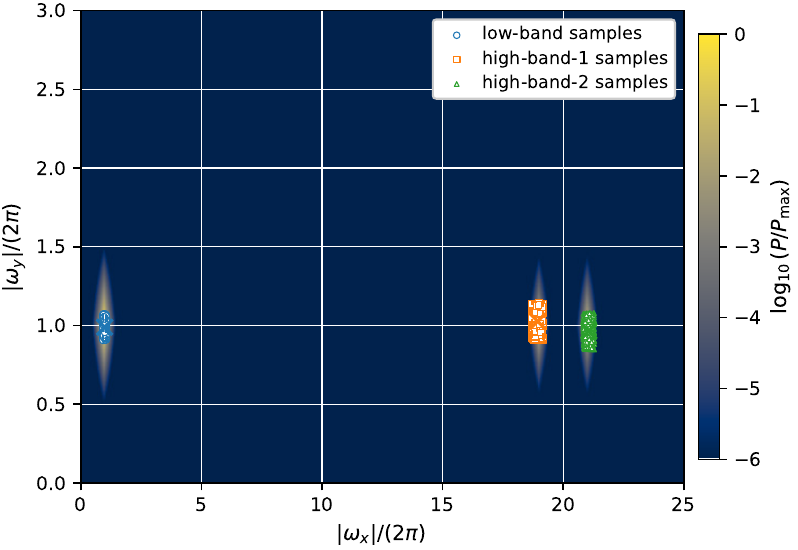}\caption{Detected spectral peaks and sampled feature frequencies}\end{subfigure}\hspace{0.03\textwidth}
\begin{subfigure}{0.41\textwidth}\includegraphics[width=\linewidth]{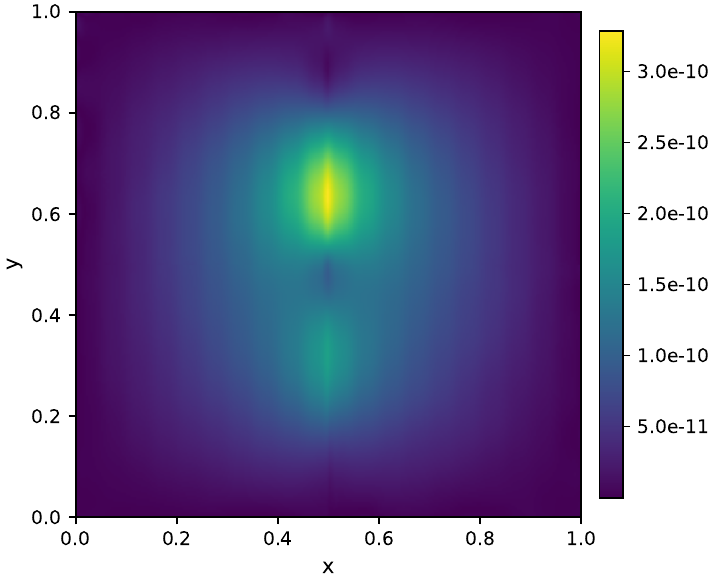}\caption{Pointwise absolute error}\end{subfigure}
\caption{Example~\ref{sec:two_d_manufactured}: PDE-informed spectral
localization for SL-MsRaNN-CM. In (a), the background color
shows the normalized joint spectrum computed from the known coefficient
and source terms, while the markers show the frequencies sampled for the
low-frequency group and the two detected high-frequency groups. Their
concentration near the spectral peaks illustrates the localization of
the randomized features. Panel (b) shows the pointwise absolute error
of the distribution-adapted solution}
\label{fig:two_d_spectral}
\end{figure}

A $256\times256$ joint FFT of $A_{11}$, $A_{22}$, and $f$ identifies the
generator $(20,0)$ cycles per unit length. The first two families, centered
at $(19,1)$ and $(21,1)$ cycles per unit length, increase the captured mass
from $\mathcal E_1=0.539456$ to $\mathcal E_2=0.987012$ and give $K=2$ for
$\tau_{\rm spec}=0.90$. Figure~\ref{fig:two_d_spectral}(a) shows the resulting
localized feature clouds: the known PDE data determine their centers and
ranges, while random sampling within each region supplies feature diversity;
the exact solution is not used. Tables~\ref{tab:two_d_cm} and
\ref{tab:two_d_gm} show that the $2\times2$ partition consistently improves
on a global network. CM continues to improve with $N_w$, whereas GM begins
to saturate between $N_w=80$ and $100$, motivating the common $N_w=80$
setting.

\begin{table}[!htbp]
\centering
\small
\renewcommand{\arraystretch}{0.92}
\begin{tabular}{llcc}
\toprule
Study & Configuration & $e_{L^2}$ & $e_{H^1}$\\
\midrule
Capacity ($1\times1$) & $N_w=40$ & $2.689\times10^{-3}$ & $6.293\times10^{-3}$\\
& $N_w=60$ & $1.674\times10^{-4}$ & $5.065\times10^{-4}$\\
& $N_w=80$ & $7.359\times10^{-6}$ & $2.702\times10^{-5}$\\
& $N_w=100$ & $6.662\times10^{-8}$ & $3.105\times10^{-7}$\\
\midrule
Capacity ($2\times2$) & $N_w=40$ & $4.219\times10^{-5}$ & $1.948\times10^{-4}$\\
& $N_w=60$ & $3.244\times10^{-8}$ & $1.938\times10^{-7}$\\
& $N_w=80$ & $2.316\times10^{-9}$ & $8.916\times10^{-9}$\\
& $N_w=100$ & $2.090\times10^{-9}$ & $5.849\times10^{-9}$\\
\midrule
Strategy & PDE-informed & $2.691\times10^{-8}$ & $1.902\times10^{-7}$\\
& \shortstack[l]{PDE-informed +\\distribution adaptation} & $4.837\times10^{-8}$ & $2.446\times10^{-7}$\\
& Generic & $6.635\times10^{-2}$ & $2.425\times10^{-1}$\\
& {\shortstack[l]{Generic +\\restarted adaptation}} & $1.989\times10^{-5}$ & $1.223\times10^{-4}$\\
\bottomrule
\end{tabular}
\caption{Example~\ref{sec:two_d_manufactured}: SL-MsRaNN-GM results.
Capacity distributions are prescribed from the manufactured
exact solution; strategy rows use the
$2\times2$, $N_w=80$ setting. Error entries are componentwise medians
over 11 consecutive seeds.}\label{tab:two_d_gm}
\end{table}

CM adaptation of 16 group-level parameters reduces the median \(e_{L^2}\) by a factor of about \(125\); the validation-selected restarted Generic protocol reaches
errors of order $10^{-6}$. For GM,
the static PDE-informed bank is already near its observed plateau and remains
the default, while restarted Generic adaptation improves the
reported error by over three orders of magnitude without increasing the
feature count.

\FloatBarrier
\subsection{Two-dimensional non-manufactured benchmark}
\label{sec:two_d_nonmanufactured}

We use the non-manufactured two-scale benchmark reported as Example~6
in~\cite{Wang1}. It has the same square domain, homogeneous Dirichlet
condition, and divergence-form equation as
Example~\ref{sec:two_d_manufactured}, but uses a different coefficient and
source term:
\begin{equation}
\label{eq:two_d_nonmanufactured_problem}
-\nabla\cdot\bigl(a^\epsilon(\bx)\nabla u(\bx)\bigr)=-10,
\qquad \bx\in(0,1)^2,
\qquad u|_{\partial\Omega}=0.
\end{equation}
Thus $q=0$ and, in the matrix notation of Eq.~\eqref{eq:model},
$A(\bx)=a^\epsilon(\bx)I$. The comparison reported here uses
$\epsilon=5\times10^{-2}$, for which
\begin{equation}
\label{eq:two_d_nonmanufactured_coefficient}
 a^\epsilon(\bx)=\frac{1.5+\sin(2\pi x_1/\epsilon)}{1.5+\sin(2\pi x_2/\epsilon)}+
 \frac{1.5+\sin(2\pi x_2/\epsilon)}{1.5+\cos(2\pi x_1/\epsilon)}+
 \sin(4x_1^2x_2^2)+1.
\end{equation}

The exact solution is unavailable; a finite-difference solution on a $2000\times2000$ interval grid is used only for error evaluation. A single global SL-MsRaNN-GM uses 96 composite cells per unit length with Gauss order 5, edge quadrature of order 6, $\gamma_{\rm bd}=10$, and a $2{:}1{:}K$ static feature bank.

{
Because $f=-10$ has no nonzero Fourier mode after centering, this example
invokes the coefficient-carrier branch defined in
Section~\ref{sec:pde_spectral_localization}. A $512\times512$ folded FFT is
applied to the known coefficient. In folded transform-bin coordinates, we use
{
$p_{\rm cut}^{A}=4$, $\tau_A=10^{-2}$, and
$R_{\rm nms}^{\rm idx}=2$} in
Eq.~\eqref{eq:coefficient_carrier_initialization}. The two fundamental
directional carriers are $(20,0)$ and $(0,20)$ cycles per unit length; for the
analytic coefficient in Eq.~\eqref{eq:two_d_nonmanufactured_coefficient}, this
is equivalent to reading its known carrier scale $1/\epsilon=20$ and does not
use the reference solution. The captured coefficient spectral mass is $\mathcal E_K^{A}$ from
Eq.~\eqref{eq:coefficient_carrier_mass}. The level $0.90$ is first crossed at
$K=5$, since
$\mathcal E_4^{A}=0.8904<0.90<\mathcal E_5^{A}=0.9452$. We nevertheless
prescribe $K\in\{2,3,5,7,9\}$ to study progressive coefficient-spectrum
enrichment. No solution data enter this construction. The bandwidth
multiplier is fixed at $2.0$, and neither validation-based bandwidth screening
nor nonlinear distribution-parameter adaptation is used.
}

\begin{figure}[!htbp]
\centering
\begin{subfigure}{0.36\textwidth}\includegraphics[width=\linewidth]{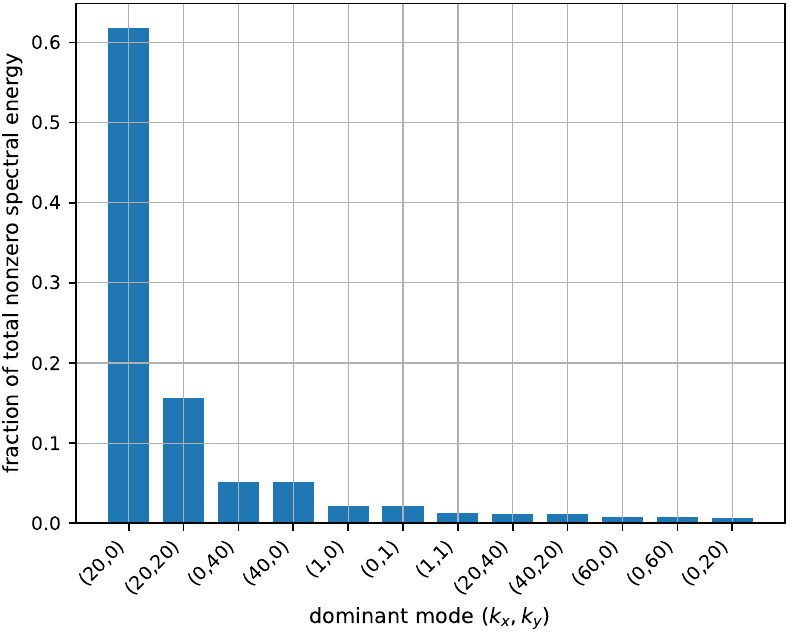}\caption{Dominant coefficient modes}\end{subfigure}\hspace{0.03\textwidth}
\begin{subfigure}{0.36\textwidth}\includegraphics[width=\linewidth]{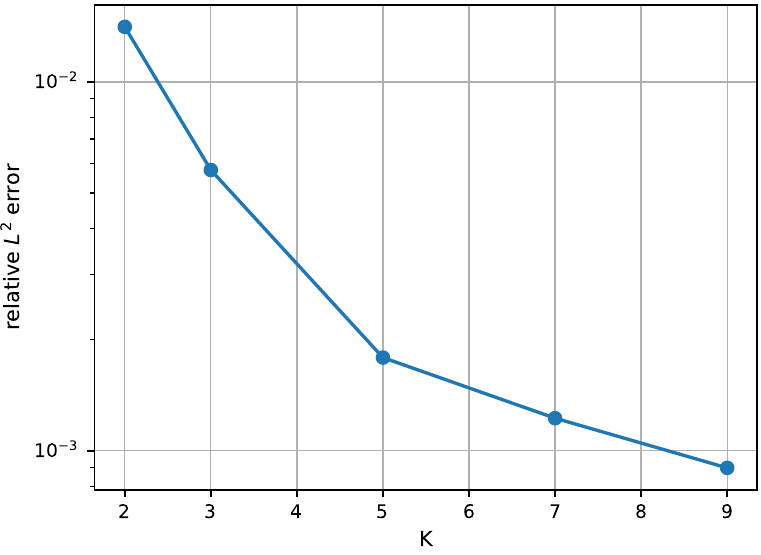}\caption{Accuracy versus $K$}\end{subfigure}
\caption{Example~\ref{sec:two_d_nonmanufactured}: coefficient-only
spectral localization. The left plot shows the dominant coefficient
modes, while the right plot shows the reduction in relative $L^2$
error as additional coefficient-carrier centers are retained. The
reference solution is used only for error evaluation}
\label{fig:coefficient_only}
\end{figure}

At $N_w=320$, increasing $K$ from 2 to 9 raises captured
coefficient spectral mass from $0.6675$ to $0.9856$ and reduces median
$e_{L^2}$ from $1.410\times10^{-2}$ to $8.99\times10^{-4}$. At $K=9$,
increasing $N_w$ from 200 to 320 further improves accuracy. The
corresponding sweeps show systematic gains when additional
coefficient-carrier centers are retained and, separately at fixed $K$, when
within-group feature density is increased. Because $K$ also changes the total
feature count, the first trend is interpreted as spectral enrichment rather
than a fixed-capacity isolation of spectral coverage.
Tables~\ref{tab:k_sweep} and
\ref{tab:nw_sweep_nonmanufactured}, together with
Figure~\ref{fig:coefficient_only}, summarize the two enrichment trends.
For reference, the final relative $L^2$
error is also smaller than the neural-network values previously reported
for the same benchmark in~\cite{Wang1}
(Table~\ref{tab:external_2d}); because the computational protocols
differ, this comparison is intended as an accuracy reference rather
than a controlled cost comparison.

\begin{table}[!htbp]
\centering
\small
\renewcommand{\arraystretch}{0.92}
\begin{tabular}{cccc}
\toprule
$K$ & Captured coefficient spectral mass & Total features & $e_{L^2}$\\
\midrule
2 & $0.6675$ & 1600 & $1.410\times10^{-2}$\\
3 & $0.8352$ & 1920 & $5.771\times10^{-3}$\\
5 & $0.9452$ & 2560 & $1.789\times10^{-3}$\\
7 & $0.9697$ & 3200 & $1.226\times10^{-3}$\\
9 & $0.9856$ & 3840 & $8.99\times10^{-4}$\\
\bottomrule
\end{tabular}
\caption{Example~\ref{sec:two_d_nonmanufactured}: coefficient-spectrum
enrichment at fixed $N_w=320$. Entries are medians over 11 consecutive
seeds.}
\label{tab:k_sweep}
\end{table}

\begin{table}[!htbp]
\centering
\small
\renewcommand{\arraystretch}{0.92}
\begin{tabular}{cccc}
\toprule
$N_w$ & Total features & $e_{L^2}$ & $e_{H^1}$\\
\midrule
200 & 2400 & $1.080\times10^{-2}$ & $1.023\times10^{-1}$\\
240 & 2880 & $2.193\times10^{-3}$ & $2.487\times10^{-2}$\\
280 & 3360 & $1.247\times10^{-3}$ & $1.678\times10^{-2}$\\
320 & 3840 & $8.99\times10^{-4}$ & $1.391\times10^{-2}$\\
\bottomrule
\end{tabular}
\caption{Example~\ref{sec:two_d_nonmanufactured}: feature-width trend
for SL-MsRaNN-GM at fixed $K=9$. Entries are medians over 11 consecutive
seeds.}
\label{tab:nw_sweep_nonmanufactured}
\end{table}

\begin{table}[!htbp]
\centering
\small
\renewcommand{\arraystretch}{0.92}
\begin{tabular}{lc}
\toprule
Method & Relative $L^2$ error\\
\midrule
PINN & $9.133\times10^{-1}$\\
MscaleDNN & $3.096\times10^{-2}$\\
DRM & $2.681\times10^{-2}$\\
SRBFNN & $3.150\times10^{-3}$\\
SL-MsRaNN-GM & $8.99\times10^{-4}$\\
\bottomrule
\end{tabular}
\caption{Example~\ref{sec:two_d_nonmanufactured}: reported relative
$L^2$ errors on the same benchmark. External values are from
\cite{Wang1}; differing protocols make this an accuracy reference
rather than a controlled cost comparison.}
\label{tab:external_2d}
\end{table}

\FloatBarrier
\subsection{Three-dimensional perforated domain}
\label{sec:three_d_perforated}

We consider the three-dimensional perforated-domain benchmark
introduced in~\cite{Li},
\begin{equation}
 -\nabla\cdot(A\nabla u)+\pi^2u=f.
\end{equation}
The domain is the unit cube with eight large and 27 small spherical
holes, all carrying physical Dirichlet data. The reference article
specifies the numbers of large and small holes but does not provide
their exact centers and radii. We therefore use the perforation geometry
reconstructed from the corresponding legacy implementation. Here
the 27 small holes are the balls
$B(\bc,0.04)$ with $\bc\in\{0.1,0.5,0.9\}^3$, and the eight large holes are
$B(\bc,0.09)$ with $\bc\in\{0.3,0.65\}^3$. Thus the computational domain is
the unit cube with the closures of these 35 balls removed. The manufactured
data are defined by
$f=-\nabla\cdot(A\nabla u)+\pi^2u$ in the perforated domain and
$g=u|_{\partial\Omega}$ on both the outer cube and all spherical boundaries.
The coefficient and manufactured solution are
\begin{align}
 A&=1+0.5\prod_{i=1}^{3}\cos(2\pi x_i/\epsilon_i),\qquad
 (\epsilon_1,\epsilon_2,\epsilon_3)=(1/5,1/10,1/15),\\
 u&=\prod_{i=1}^{3}\sin(\pi x_i)+0.05\prod_{i=1}^{3}\sin(2\pi x_i/\epsilon_i).
\end{align}
SL-MsRaNN-CM uses the $2{:}1{:}1$ architecture with $N_w=200$ per group. The global training set contains 8000 interior Sobol-rejection points, 2400 outer-boundary points, and 100 points on each spherical surface. Independent sets with the same sizes are used for validation; 20000 additional points are reserved for reported errors. The weights are $\gamma_{\rm bd}=10$ and, in the capacity study with a $2^3$ disjoint partition, $\gamma_{\rm int}=100$.

DCT-II and DST-I transforms on $64^3$ grids identify the low center
$(\pi,\pi,\pi)$ and one independent micro-scale family at
$(10\pi,20\pi,30\pi)$. Both normalized spectra use a relative
significance threshold of $10^{-3}$, and accepted three-dimensional centers
are separated by at least three transform indices in the maximum norm. Its normalized coverage is $\mathcal E_1=1$, so
$\tau_{\rm spec}=0.90$ gives $K=1$ before bandwidth screening. The capacity
rows in Table~\ref{tab:three_d} improve systematically with $N_w$ for both
layouts. The $2^3$ partition is more accurate at each common width but incurs
the assembly and interface cost of eight local systems; the final
PDE-informed study therefore uses the global layout.

\begin{table}[!htbp]
\centering
\small
\renewcommand{\arraystretch}{0.92}
\resizebox{\textwidth}{!}{%
\begin{tabular}{llccc}
\toprule
Study & Configuration & $e_{L^2}$ & $e_{H^1}$ & Time (s)\\
\midrule
Capacity ($1^3$) & $N_w=80$ & $4.477\times10^{-3}$ & $1.920\times10^{-2}$ & $0.32$\\
& $N_w=120$ & $1.413\times10^{-3}$ & $6.621\times10^{-3}$ & $0.45$\\
& $N_w=160$ & $5.344\times10^{-4}$ & $1.762\times10^{-3}$ & $0.68$\\
& $N_w=200$ & $2.563\times10^{-4}$ & $9.802\times10^{-4}$ & $1.08$\\
& $N_w=240$ & $1.234\times10^{-4}$ & $4.426\times10^{-4}$ & $1.20$\\
\midrule
Capacity ($2^3$) & $N_w=80$ & $3.690\times10^{-3}$ & $1.094\times10^{-2}$ & $5.05$\\
& $N_w=120$ & $6.666\times10^{-4}$ & $2.616\times10^{-3}$ & $11.77$\\
& $N_w=160$ & $1.359\times10^{-4}$ & $5.232\times10^{-4}$ & $24.00$\\
& $N_w=200$ & $3.601\times10^{-5}$ & $1.671\times10^{-4}$ & $39.08$\\
& $N_w=240$ & $1.389\times10^{-5}$ & $7.554\times10^{-5}$ & $68.55$\\
\midrule
Strategy & PDE-informed & $2.279\times10^{-3}$ & $8.682\times10^{-3}$ & $6.66$\\
& PDE-informed + distribution adaptation & $1.048\times10^{-6}$ & $4.699\times10^{-6}$ & $155.92$\\
& Generic & $3.181\times10^{-1}$ & $1.013\times10^{0}$ & $1.15$\\
& {Generic + restarted adaptation} & $1.786\times10^{-4}$ & $6.677\times10^{-4}$ & $523.22$\\
\bottomrule
\end{tabular}
}
\caption{Example~\ref{sec:three_d_perforated}: SL-MsRaNN-CM results on
the perforated three-dimensional domain.
Capacity distributions are prescribed from the manufactured
exact solution; strategy rows use the global $N_w=200$
setting. For each configuration, every reported value comes from
the median-ranked realization among 11 consecutive feature seeds.}
\label{tab:three_d}
\end{table}

\begin{figure}[htbp]
\centering
\begin{subfigure}{0.22\textwidth}\includegraphics[width=\linewidth]{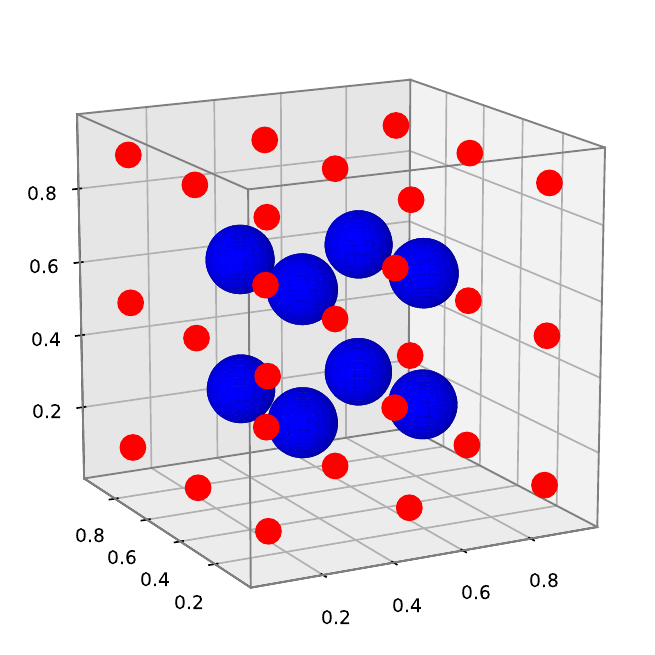}\caption{Geometry}\end{subfigure}\hfill
\begin{subfigure}{0.22\textwidth}\includegraphics[width=\linewidth]{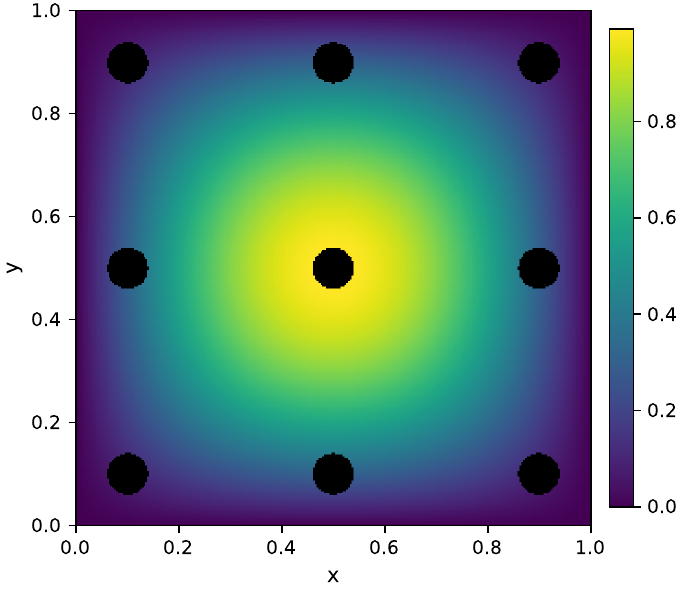}\caption{SL-MsRaNN-CM}\end{subfigure}\hfill
\begin{subfigure}{0.22\textwidth}\includegraphics[width=\linewidth]{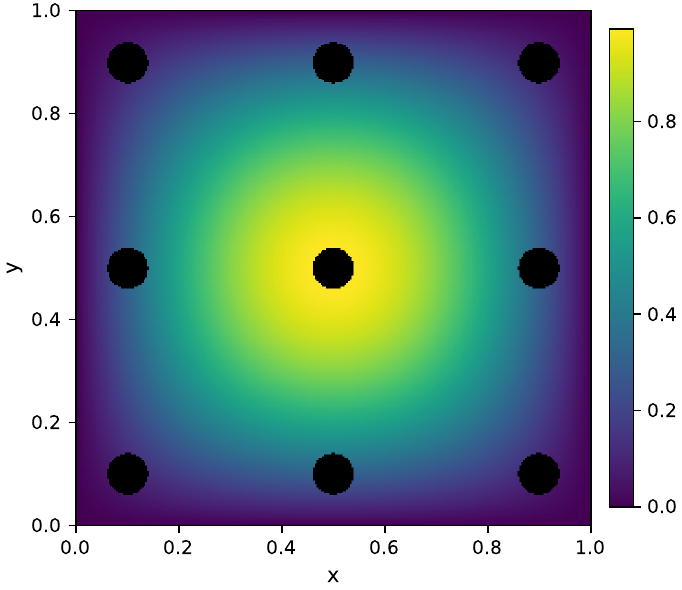}\caption{Exact solution}\end{subfigure}\hfill
\begin{subfigure}{0.22\textwidth}\includegraphics[width=\linewidth]{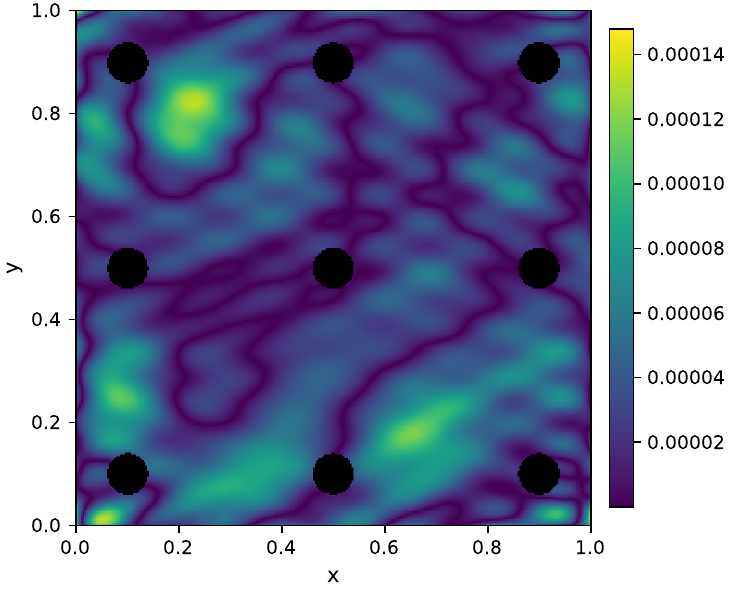}\caption{Absolute error}\end{subfigure}
\caption{Perforated-domain geometry and the slice $x_3=0.5$ for
the solution selected by the restarted Generic adaptation protocol. Holes
intersecting the slice are masked}
\label{fig:three_d}
\end{figure}

With the global layout, adaptation reduces representative $e_{L^2}$ from
$2.279\times10^{-3}$ to $1.048\times10^{-6}$. The
validation-selected restarted Generic protocol reaches
$1.786\times10^{-4}$, while the PDE-informed initialization followed by
same-bank adaptation attains the lower reported error. Figure~\ref{fig:three_d}
visualizes the Generic realization selected by the restarted protocol;
Table~\ref{tab:three_d} compares the complete strategies rather than isolating
the outer update alone.

For order-of-magnitude context, Li et al. (\cite{Li}) report relative errors
$3.57\times10^{-2}$, $1.23\times10^{-2}$, $8.22\times10^{-3}$, and
$1.09\times10^{-2}$ for Mscale, WWP, SD$^2$NN2, and SD$^2$NN3. Their geometry
and protocols differ, so these values indicate only the reported error scale
and do not constitute a direct comparison.

\FloatBarrier
\subsection{Eight-dimensional tensor benchmark}
\label{sec:eight_d_tensor}

We consider the eight-dimensional variable-coefficient problem on
$\Omega=(0,1)^8$,
\begin{equation}
-\nabla\cdot\bigl(A(\bx)\nabla u(\bx)\bigr)=f(\bx),
\qquad \bx\in\Omega,
\qquad u|_{\partial\Omega}=0.
\end{equation}
Let $\boldsymbol\kappa=(2,4,8,16,16,8,4,2)$. The coefficient and
manufactured solution are
\begin{equation}
A(\bx)=1+\frac18\sum_{i=1}^{8}\cos(\kappa_i\pi x_i),
\qquad
u(\bx)=\prod_{i=1}^{8}\sin(\pi x_i).
\end{equation}
The forcing is generated analytically as
\begin{equation}
\begin{aligned}
f(\bx)
&=-\nabla\cdot\bigl(A(\bx)\nabla u(\bx)\bigr)\\
&=8\pi^2 A(\bx)u(\bx)
+\frac{\pi^2}{8}\sum_{i=1}^{8}\kappa_i
\sin(\kappa_i\pi x_i)\cos(\pi x_i)
\prod_{j\ne i}\sin(\pi x_j).
\end{aligned}
\end{equation}
The tensor product in $u$ makes the boundary data homogeneous on all
16 faces, while the coordinate-dependent frequencies in $A$ generate
anisotropic sum--difference sidebands in $f$.

The problem uses rank-one tensor features~\eqref{eq:tensorfeature}. The exact
solution contains the base tensor sine mode $(1,\ldots,1)$, while $A$
generates higher source sidebands. Coordinatewise DCT-II/DST-I detectors use
128 points and 64 anchors in the other coordinates. The relative
thresholds are $10^{-2}$ for coefficient modes, $5\times10^{-4}$ for source
modes, and $5\times10^{-3}$ for an unexplained source mode to generate a new
family; at most four unexplained families may be retained. Rule~\eqref{eq:sideband}
classifies all retained higher source modes as coefficient-induced, leaving
no unexplained family; hence $K=0$ before $\tau_{\rm spec}$ is active.

\begin{figure}[htbp]
\centering
\includegraphics[width=0.48\textwidth]{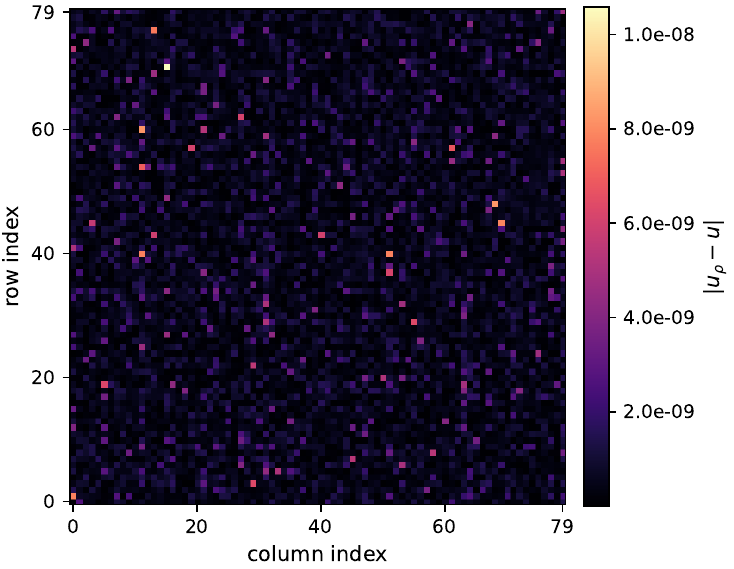}
\caption{Example~\ref{sec:eight_d_tensor}: Absolute error of the
distribution-adapted eight-dimensional solution on an independent
6400-point visualization set, arranged as an $80\times80$ image. The axes
denote sample indices rather than physical coordinates}
\label{fig:eight_d_error}
\end{figure}

SL-MsRaNN-CM uses $N_w=600$ per group (1800 tensor features), 15000 Sobol
interior points, 200 points on each boundary face, and independent validation
sets of 8000 interior and 100 points per face; the tabulated
errors use a separate 10000-point report set, while
Figure~\ref{fig:eight_d_error} uses an independent 6400-point visualization
set; $\gamma_{\rm bd}=10$. Table~\ref{tab:eight_d} shows steady width
convergence, with $N_w=600$ used for adaptation. At $K=0$, screening precedes
adaptation of 32 distribution parameters, reducing representative $e_{L^2}$
from $7.171\times10^{-6}$ to $1.665\times10^{-8}$. Thus the operator-aware
construction separates the solution-compatible base mode from induced
sidebands without a full tensor grid.

\begin{table}[!htbp]
\centering
\small
\renewcommand{\arraystretch}{0.92}
\resizebox{\textwidth}{!}{%
\begin{tabular}{llccc}
\toprule
Study & Configuration & $e_{L^2}$ & $e_{H^1}$ & Time (s)\\
\midrule
Capacity & $N_w=200$ & $4.698\times10^{-4}$ & $5.716\times10^{-4}$ & $1.77$\\
& $N_w=400$ & $6.750\times10^{-5}$ & $8.610\times10^{-5}$ & $5.11$\\
& $N_w=600$ & $2.716\times10^{-5}$ & $3.632\times10^{-5}$ & $6.99$\\
& $N_w=800$ & $1.133\times10^{-5}$ & $1.558\times10^{-5}$ & $20.09$\\
\midrule
Strategy & PDE-informed & $7.171\times10^{-6}$ & $1.009\times10^{-5}$ & $23.09$\\
& PDE-informed + distribution adaptation & $1.665\times10^{-8}$ & $2.250\times10^{-8}$ & $964.43$\\
\bottomrule
\end{tabular}
}
\caption{Example~\ref{sec:eight_d_tensor}: tensor SL-MsRaNN-CM
results. Capacity distributions are prescribed from the
manufactured exact solution; strategy rows use
$N_w=600$. For each configuration, every reported value comes
from the median-ranked realization among 11 consecutive feature seeds.}
\label{tab:eight_d}
\end{table}

Table~\ref{tab:eight_d_external} retains the FMPINN result from~\cite{lixian}
on the same problem. The error differs by nearly six orders of magnitude;
reported times provide descriptive context only because architectures,
solvers, hardware, and timing conventions differ.

\begin{table}[!htbp]
\centering
\small
\renewcommand{\arraystretch}{0.92}
\begin{tabular}{lcc}
\toprule
Method & Relative error & {Reported time (s; different protocols)}\\
\midrule
FMPINN & $1.378\times10^{-2}$ & $21035.011$\\
SL-MsRaNN-CM & $1.665\times10^{-8}$ & $964.43$\\
\bottomrule
\end{tabular}
\caption{Example~\ref{sec:eight_d_tensor}: reported results on the same
eight-dimensional benchmark. The SL-MsRaNN-CM row uses PDE-informed
initialization and distribution adaptation. The FMPINN values are from~\cite{lixian};
the differing computational protocols make the timing an external
reference rather than a controlled comparison.}
\label{tab:eight_d_external}
\end{table}

\FloatBarrier
\section{Conclusion}
\label{sec:conclusion}

We developed spectrally localized randomized neural trial spaces for
multiscale PDEs using only known coefficient and source information. The
construction assigns smooth and oscillatory random features to localized
frequency regions, separates fixed feature randomness from a small set of
distribution parameters, and retains a linear least-squares solve for the
output coefficients. SL-MsRaNN-CM and SL-MsRaNN-GM are strong-collocation and
local-Galerkin discretizations, respectively, of this same trial space. Both
can also be combined with disjoint spatial localization when local trial
spaces are advantageous.

The numerical experiments support three main conclusions. First,
appropriate spectral placement is a major determinant of accuracy at
fixed architecture and feature budget. Relevant high-frequency
spectral regions and the corresponding number $K$ of retained groups
can be identified from coefficient and source information without using
exact-solution samples: with $\tau_{\rm spec}=0.90$, the PDE-informed
detector selects $K=2$, $2$, and $1$ in the one-dimensional,
manufactured two-dimensional, and three-dimensional benchmarks,
respectively. The non-manufactured
experiment shows a systematic reduction in error as additional
coefficient-carrier centers and their associated feature groups are retained;
because this sweep also increases the trial-space dimension, it is interpreted
as spectral enrichment rather than a fixed-capacity isolation of coverage.
Separately, the fixed-$K$ width sweep shows a further gain from increasing
feature density within the selected families. The tensor experiment further demonstrates that
operator-aware filtering can return $K=0$ when all significant higher source
modes are explained as coefficient-generated sidebands.
Second, spatial localization can complement spectral localization by
reducing the approximation burden of local trial spaces, as observed
in the low-dimensional Galerkin experiments. Third, low-dimensional
distribution-parameter adaptation is useful when the initial spectral regions
require further adjustment, but is unnecessary when the localized
feature bank is already near the observed accuracy plateau under the
chosen discretization. In all cases, once the feature distribution has been
selected, the reported approximation is recomputed from the
unregularized column-scaled linear least-squares system.

Taken together, the results identify the spectrally localized randomized
neural trial space as the common approximation mechanism. SL-MsRaNN-CM and
SL-MsRaNN-GM realize this space through strong and weak PDE enforcement,
respectively, while preserving a linear solve for the output layer. Natural
extensions include adaptive detectors for nonperiodic or less structured
coefficient fields, a posteriori allocation of features among detected
spectral regions, and time-dependent multiscale operators.

\section*{Declarations}

\noindent\textbf{Funding.}
This work was supported by the National Natural Science Foundation of China
(Grant No.~92470115) and the China Postdoctoral Science Foundation
(Grant No.~2025M783132).

\medskip
\noindent\textbf{Author contributions.}
Jingbo Sun: Methodology, Software, Investigation, Formal analysis,
Visualization, Funding acquisition, Writing--original draft. Shuxing Cao:
Methodology, Software, Investigation, Writing--review and editing. Fei Wang:
Conceptualization, Methodology, Validation, Project administration, Funding
acquisition, Writing--review and editing. All authors read and approved the
final manuscript.

\medskip
\noindent\textbf{Data availability.}
This is a physics-driven computational study and does not use experimental or
externally collected datasets. All numerical results were generated from the
PDE models and parameter settings specified in the article; consequently, no
independent research dataset is required to interpret the reported findings.
The supporting implementation and generated numerical outputs are available
from the corresponding author upon reasonable request.

\medskip
\noindent\textbf{Competing interests.}
The authors have no relevant financial or non-financial interests to
disclose.

\end{document}